\documentclass{article}
\usepackage{mathtools}
\usepackage{graphicx} 
\usepackage{bbm}
\usepackage{stmaryrd,mathrsfs}
\usepackage{lipsum}
\usepackage{bbm}
\usepackage{amsthm}
\usepackage{amsmath,amsfonts,amssymb}
\usepackage{array}
\usepackage{multicol}
\usepackage{empheq}
\usepackage{enumitem}

\theoremstyle{plain}
\newtheorem{thm}{Theorem}[section]
\newtheorem{proposition}[thm]{Proposition}

\newtheorem{lemma}[thm]{Lemma}

\theoremstyle{definition}
\newtheorem{remark}[thm]{Remark}
\newtheorem{definition}[thm]{Definition}

\newtheorem*{sketch of proof}{Sketch of proof}

\newtheorem*{Physics Principle}{Generalized Hamilton Principle}

\usepackage{empheq} 
\usepackage{caption} 
\usepackage{xcolor}

\RequirePackage[left=2.5cm,right=2.5cm,top=2.5cm,bottom=3cm]{geometry} 
\usepackage[hidelinks]{hyperref}

\def\[#1\]{\begin{align*}#1\end{align*}}
\def\be#1\ee{\begin{align}#1\end{align}}
\def\bea#1\eea{\begin{align}#1\end{align}}
\def\ben#1\een{\begin{align*}#1\end{align*}}

\newtheoremstyle{theorem}{0.5cm}{0.5cm}%
   {}
   {}
   {}
   {2ex}
\theoremstyle{theorem}
\newtheorem{theorem}{Theorem}[section]

\begin{document}

\title{Well-posedness of the Cosserat-Poincaré Equation}
\author{Eliot Thys, Fr\'ed\'eric Boyer,\\Yacine Chitour, Petri Kokkonen, Swann Marx, Clément Moreau}
\date{\today}

\maketitle

\tableofcontents

\section{Introduction}

Beam models describe the mechanics of slender structures ranging from
wind turbine blades~\cite{Wang2017BeamDyn} to intravascular
guidewires~\cite{tang2012stable}. In the Cosserat model~\cite{Cosserat1909}, a beam is represented by a continuous family of rigid cross-sections, each
with its own position and orientation defining an element of the group of displacements $\mathrm{SE}(3)$. This description accommodates large
deflections and rotations and is widely used in bio-inspired
robotics~\cite{armanini2023soft}. 
Poincaré's approach to mechanics~\cite{poincare1901forme} yields a formulation of the equations of motion in terms of velocities and strains expressed in the moving frame of each cross-section~\cite{boyer2011macrocontinuous}. 
Following the previous work of the authors
\cite{thys2026bioinspiredcontrolmodelsnake}, we call the resulting system the Cosserat-Poincaré equations and propose a systematic approach by considering a more general dynamics on a matrix Lie group $G\subset \mathbb{R}^{k\times k}$ for $k\in \mathbb{N}$. Under a linear elastic constitutive law, the Cosserat-Poincaré equation forms a first-order semilinear hyperbolic system
with a quadratic nonlinearity due to the Lie group structure of the beam.

In this paper, the Cosserat-Poincaré equation is studied for an unforced elastic beam with two free ends, but the methods presented can be extended to clamped ends, i.e, Dirichlet boundary conditions. Our main result is global existence and uniqueness of mild solutions to~\eqref{eq: Cauchy problem} for arbitrary initial data in the energy space $X=L^2(0,1)$. For sufficiently regular initial data satisfying the boundary compatibility conditions, the corresponding mild solutions are global strong solutions.

Several related well-posedness results are available for geometrically exact beams. For the intrinsic beam model with boundary feedback, Rodriguez and Leugering~\cite{rodriguez2020boundaryfeedbackstabilizationintrinsic} established global existence and exponential stability for sufficiently small, compatible $H^1$ or $H^2$ initial data. Rodriguez~\cite{Rodriguez2022Networks} proved local well-posedness for tree-shaped networks of beams. 
For nonlinearly viscoelastic rods, Antman and Seidman~\cite{antman2005parabolic} proved global existence and uniqueness under constitutive assumptions involving the dissipative terms.

The main difficulty is to construct solutions with regularity controlled by the conserved energy. The energy controls the $L^2$ norm of the state but provides no direct bound on its $H^1$ norm. Thus, a local existence theory in $H^1$ alone does not yield global existence. At the energy level, the product of two $L^2$ functions belongs to $L^1$ and need not belong to $L^2$. Consequently, the quadratic nonlinearity does not map $L^2$ into itself. This prevents a direct application of the contraction mapping principle in $C([0,T];L^2)$.

Our proof builds on an argument of Tartar~\cite[Section~V]{tartar2005compensation}, revisited by Bianchini and Staffilani~\cite{bianchini2020revisitation}
for the Cauchy problem on the real line. Rodriguez and Leugering~\cite[Section~1.4]{rodriguez2020boundaryfeedbackstabilizationintrinsic} noted the relevance of Tartar's structural condition to the quadratic term in the Cosserat-Poincaré equations. Here we exploit this structure at the $L^2$ level on a bounded interval: under our assumptions on the constitutive law, the quadratic term satisfies an algebraic condition called \emph{null condition}, which gives the appropriate  estimate of the nonlinear term (cf. Lemma~\ref{lemma:quadratic estimate})  and allows one to prove the global in time well-posedness using a Banach fixed-point argument. 

The paper is organized as follows. Section 2 gathers the main notation and statements of our results. We provide in Section 3 the proof of the main theorems and we conclude by an Annex section where we collect several technical results.

\section{Cosserat-Poincaré equation and main results}
In this section, we first recall the Cosserat-Poincaré equation, as it has been precisely presented in \cite{thys2026bioinspiredcontrolmodelsnake}, 
and then we give our the well-posedness results.
\subsection{Cosserat beam and equation}
A Cosserat beam is a continuous family of rigid cross-sections indexed by a material coordinate $x\in[0,1]$. For each $x\in[0,1]$, the position and the orientation of the rigid section are characterized by the group of isometries $SE(3):=SO(3) \rtimes \mathbb{R}^3$ \cite{arnold1989mathematical,holm1998eulerpoincareequationssemidirectproducts}, where $SO(3)$ denotes the special orthogonal group of $\mathbb{R}^3$. However,
in some specific mechanical settings, the section of the Cosserat beam can be represented as different Lie groups: planar configurations can be described using $SE(2)$, whereas
models retaining only the orientations of the cross-sections
may be formulated using $SO(3)$. To formulate the existence problem in a common mathematical
framework, we consider in this paper that the sections will be described by a matrix Lie group $G\subset \mathbb{R}^{k\times k}$ with $k\in \mathbb{N}$. Denoting $n\in\mathbb{N}$ as the dimension of the Lie group $G$ and its Lie algebra $\mathfrak{g}$, we fix a basis of $\mathfrak{g}$ and identified it with the vector space $\mathbb{R}^n$ using the coordinate isomorphism
 \begin{equation}\label{def : identification} \widehat{} : \mathbb{R}^n \rightarrow \mathfrak{g}\end{equation} of inverse $(\cdot)^\vee{} : \mathfrak{g} \rightarrow \mathbb{R}^n$. In particular, the Lie bracket $[\cdot,\cdot]_\mathfrak{g}:\mathfrak{g}\times\mathfrak{g} \rightarrow \mathfrak{g}$ of the Lie algebra $\mathfrak{g}$ induces on the vector space $\mathbb{R}^n$ a Lie bracket $[\cdot,\cdot]:\mathbb{R}^n\times \mathbb{R}^n \rightarrow \mathbb{R}^n$ defined as $[\zeta_1,\zeta_2] :=  \big([\widehat{\zeta_1},\widehat{\zeta_2}]_\mathfrak{g}\big)^\vee$ for all $\zeta_1,\zeta_2 \in\mathbb{R}^n$.
 Last the operator $\operatorname{ad}$ is defined by 
\begin{equation}
\label{eq:ad}\begin{aligned}
\operatorname{ad} : \mathbb{R}^n &\rightarrow \mathscr{L}(\mathbb{R}^n,\mathbb{R}^n)\\
\zeta &\mapsto \operatorname{ad}_{\zeta}(\cdot)=[\zeta,\cdot].
\end{aligned}
\end{equation}

For the rest of this paper, \emph{a configuration of the beam} is represented by a function $g : [0,1] \rightarrow G$.
For a fixed time horizon $T>0$, a \emph{motion of a Cosserat beam} is a function of the form $g : [0,T]\times [0,1] \rightarrow G$. (Regulatity of a configuration or a movement will depend on the context and will be specified.) In particular, given a movement of a Cosserat beam, we can define the time twists and the space twists of the movement.
\begin{definition}[Time twist and space twist]
For a movement of a Cosserat beam $g\in \mathscr{C}^1([0,T]\times[0,1];G)$, we define its \emph{time twist} $\eta_g$ and \emph{space twist} $\xi_g$ as the elements of $\mathscr{C}^0([0,T]\times[0,1];\mathbb{R}^n)$ given respectively by
\begin{equation}\label{eq:VT}
    \eta_g := ( g^{-1}\partial_tg)^\vee
\end{equation}
and
\begin{equation}\label{eq:ST}
    \xi_g := ( g^{-1}\partial_xg)^\vee.
\end{equation}
where $\partial_t$ and $\partial_x$ denote the partial derivatives with respect to the first and second variables.
\end{definition}

Consider a movement of a Cosserat beam $g : [0,T]\times [0,1] \rightarrow G$. Due to the geometric structure of the Lie group $G$, the time twist $\eta_g$ and space twist $\xi_g$ satisfy the following equation called \emph{structure equation}
\begin{equation}\label{eq:structure}
\partial_x\eta_g-\partial_t\xi_g=[\eta_g,\xi_g]
\quad \textrm{ on } [0,T]\times [0,1].
\end{equation}
Conversely, as proven in \cite[Chapter 3, Theorem 6.1]{sharpe2000differential}
or \cite[Lemma 4.3]{rodriguez2020boundaryfeedbackstabilizationintrinsic}, for any functions $\eta,\xi\in \mathscr{C}^1([0,T]\times[0,1];\mathbb{R}^n)$ satisfying the structure equation~\eqref{eq:structure}, there exists a unique solution $g\in \mathscr{C}^2([0,T]\times[0,1];G)$, up to the constant $g(0,0)\in G$, such that $\eta=\eta_g$ and  $\xi=\xi_g$.

Assume the beam is subjected to an internal stress $\Lambda : [0,T] \times [0,1]\rightarrow \mathbb{R}^n$, the dynamics of the space twist $\eta_g,\xi_g$ satisfies the partial differential equation 
(\cite{boyer2010poincare} and \cite{thys2026bioinspiredcontrolmodelsnake})
\begin{equation}\label{eq:dynamique pure}
I\partial_t\eta-\partial_x\Lambda-\operatorname{ad}_{\eta}^T(I\eta)+\operatorname{ad}_{\xi}^T\Lambda=0, \quad \textrm{ on } [0,T]\times [0,1]\end{equation}
with the \emph{inertia matrix} $I\in \mathbb{R}^{n\times n}$ that is assumed to be a diagonal positive definite matrix.
Moreover, it is supposed that the \emph{stress} $\Lambda$ depends linearly on to the \emph{strain} $\varepsilon := \xi_g-\xi_0$ through the constitutive law 
\begin{equation}\label{eq:constitutive law}\Lambda := H\varepsilon = H(\xi_g - \xi_0),\end{equation}
where $H\in \mathbb{R}^{n\times n}$ is a diagonal positive definite matrix referred to
as the Hookean reduced stiffness matrix and $\xi_0 : [0,1]\rightarrow \mathbb{R}^n$ is called the space twist at rest associated with a configuration $g_0 : [0,1]\rightarrow G$, i.e $\xi_0=\xi_{g_0}$ called the configuration at rest. The latter is a data of the problem, i.e., it is assumed to be known.
Therefore, combining the structure equation~\eqref{eq:structure}, the dynamical equation~\eqref{eq:dynamique pure}, the constitutive law~\eqref{eq:constitutive law} with the Neumann boundary condition 
\begin{equation}\label{def:Neumann boundary condition} \Lambda(t,0)=\Lambda(t,1)=0, \quad \textrm{ on } [0,T], \end{equation}
we deduce the following \emph{Cosserat Poincaré equation} on $[0,T]\times [0,1]$

\begin{equation}
\label{eq:Equation Cosserat forme intro}
\begin{cases}
I\partial_t\eta - H\partial_x\varepsilon - \operatorname{ad}_{\eta}^T(I\eta) + \operatorname{ad}_{\varepsilon}^T H\varepsilon + \operatorname{ad}_{\xi_0}^T H\varepsilon = 0,\\
\partial_t\varepsilon - \partial_x\eta  = [\varepsilon,\eta]+[\xi_0,\eta],\\
\varepsilon(t,0)=0, \quad \varepsilon(t,1)=0,\\
(\eta(0,x),\varepsilon(0,x))=(\eta^0(x),\varepsilon^0(x)),
\end{cases}
\end{equation}
where the time twist $\eta$ and space twist $\xi$ are the unknowns, $\operatorname{ad}$ is the linear map defined in \eqref{eq:ad}, $\xi_0 :[0,1] \rightarrow \mathbb{R}^n$ is the reference space twist and $\eta^0,\varepsilon^0 : [0,1] \rightarrow \mathbb{R}^n$ are the initial data.
\begin{remark}
    The constitutive law \eqref{eq:constitutive law} between the stress $\Lambda$ and the strain $\varepsilon$ is a standard linear elastic constitutive law used in practical applications. It assumes that the material is elastic and subject to small strains. This constitutive law can be enriched by adding a Kelvin--Voigt-type viscous contribution term \cite{Damping2013}. In this case, (\ref{eq:constitutive law}) is changed into:
\begin{equation}\label{def:stress + dissipation}
    \Lambda: = H(\xi - \xi_0)+D\dot{\xi}.
\end{equation}
where $D\in \mathbb{R}^{n\times n}$ is a symmetric definite positive matrix.
\end{remark}
\begin{remark}
In this paper, we focus on the Neumann boundary condition~\eqref{def:Neumann boundary condition}, also called free-end conditions, as it is relevant to studying the locomotion of soft robots \cite{boyer2011macrocontinuous}. However, Dirichlet boundary conditions, also called fixed-end conditions, 
\begin{equation}
    \label{def:Dirichlet condition} 
    \eta(t,0)=\eta(t,1)=0 \quad \text{ on }[0,T]
\end{equation}
can also be considered, as well as mixed boundary conditions, such as a Neumman condition at $x=0$ and a Dirichlet condition at $x=1$. In particular, mixed boundary conditions have been used in  \cite{rodriguez2020boundaryfeedbackstabilizationintrinsic}-\cite{zheng2024full} to study continuum robotic manipulators.
Note that the proof of the well-posedness of Theorem~\ref{thr : strong k=0} can be extended to Dirichlet and mixed conditions, as it would only change the expression of the semigroup~\eqref{eq:expression explicite S-}-\eqref{eq:expression explicite S+}.  
\end{remark}
We next derive a more compact formulation of 
\eqref{eq:Equation Cosserat forme intro}. Multiplying its first line of \eqref{eq:Equation Cosserat forme intro} by $I^{-1/2}$ and the second one by $H^{1/2}$, we obtain, relying on simple manipulations, an the following reformulation.
\begin{lemma}\label{lemma:reformulation cosserat}
Consider the unknown $$y = (I^{1/2}\eta,H^{1/2}\varepsilon):=(y_1,y_2)\in\mathbb{R}^{2n}$$
then equation~\eqref{eq:Equation Cosserat forme intro} becomes the following partial differential equation on $(0,T)\times(0,1)$ 
\begin{subequations}
\label{eq: equation Cosserat reformulation 1}
\begin{empheq}[left=\empheqlbrace]{align}
& \partial_ty - D \partial_x y = B(y,y) + Ly,\\
& y_2(\cdot,0)=0, \quad y_2(\cdot,1)=0, \\
&y(0,\cdot)=y^0.
\end{empheq}
\end{subequations}
where 
\begin{itemize}
\item $y^0=(I^{1/2}\eta^0,H^{1/2}\varepsilon^0)$ is the initial condition, 
\item the symmetric matrix $D\in \mathbb{R}^{2n\times 2n},B : \mathbb{R}^{2n}\times\mathbb{R}^{2n} \rightarrow \mathbb{R}^{2n}$ and $L : [0,1]  \rightarrow \mathbb{R}^{2n\times 2n}$ are defined as \begin{equation}\label{def: D,Q,L} D = \begin{pmatrix}
    0 & I^{-1/2} H^{1/2} \\  H^{1/2}I^{-1/2} & 0
\end{pmatrix}, \quad B(y,w) = \frac{1}{2}(Q(y)w + Q(w)y), \quad L=M^{-1/2} \widetilde{L} M^{-1/2}
\end{equation}
where \begin{equation}\label{def: M}M:= \operatorname{diag}(I, H), \quad Q(y)= M^{-1/2} \widetilde{Q}(M^{-1/2}y) M^{-1/2} 
\end{equation} 
and, for $z:=M^{-1/2}y=(\eta,\varepsilon),$ \begin{equation}\label{def: matrice Q}  \widetilde{Q}(z):=\widetilde{Q}(\eta,\varepsilon)=\begin{pmatrix}
    \operatorname{ad}^T_\eta I & -\operatorname{ad}^T_{\varepsilon} H\\
    H\operatorname{ad}_{\varepsilon} & 0
\end{pmatrix}, \quad \widetilde{L}:=\begin{pmatrix}
    0 &  -\operatorname{ad}^T_{\xi_0} H\\
    H\operatorname{ad}_{\xi_0} & 0
\end{pmatrix}.\end{equation}
\end{itemize}
\end{lemma}

\subsection{Functional framework}
To present the main results of this paper, we define the space $X$ and $D(A)$ defined as $$X= L^2(0,1;\mathbb{R}^{2n}), \quad D(A):=\{y=(y_1,y_2)\in H^1(0,1;\mathbb{R}^{2n}) \mid y_2(0)=y_2(1)=0\},$$
where $X$ is equipped with the standard inner product $\langle y,z\rangle_X = \int_0^1 \langle y(s),z(s) \rangle ds,$
with $\langle,\rangle$ the inner product of $\mathbb{R}^{2n}$. We reformulate equation~\eqref{eq: equation Cosserat reformulation 1} using the following Cauchy problem on $t\in[0, T]$ 
\begin{equation}\begin{cases}\label{eq: Cauchy problem}
    \dot{y}(t) = Ay(t) +  \mathcal{B}(y(t),y(t)) + \mathcal{L}y(t) \\
    y(0)=y^0
\end{cases}\end{equation}
where $A$ is defined by 
\begin{equation}\begin{aligned}\label{def:A}
    A : &\,  D(A) \rightarrow X,\\
      y&\mapsto D y', 
\end{aligned}
\end{equation}
the operators $\mathcal{B}:D(A)\times D(A) \rightarrow X$ and $\mathcal{L} : (0,1)\times D(A) \rightarrow X$ are defined pointwise as 
\begin{equation}\label{def:mathcal B L}\mathcal{B}(y,y)(x)=B(y(x),y(x)),\quad \mathcal{L}y(x)=L(x,y(x)), \quad \forall x\in(0,1)\end{equation}
where in $B,L$ are defined in \eqref{def: D,Q,L}. Note that operator $A$ is \emph{skew-adjoint} operator, i.e., $D(A)=D(A^*)$ and $A^*=-A$. 
Remark that both $\mathcal{B}$ and $\mathcal{L}$ takes value in $H^1(0,1;\mathbb{R}^{2n}) \subset X$ as the space $H^1(0,1;\mathbb{R}^{2n})$ is an algebra and $\xi_0$ is assumed to be in $H^1(0,1;\mathbb{R}^{n})$. 
Lastly, the following lemma states that $A,\mathcal{B},\mathcal{L}$ can be extended as operators in $X$, and $A$ is the infinitesimal generator of a $C_0$-semigroup.
\begin{lemma}\label{lemma:Operator S} The operators $\mathcal{B}$ and $\mathcal{L}$ can be extended to a map $$\mathcal{B}_{-1} : X \times X \mapsto L^1(0,1;\mathbb{R}^{2n}) \subset D(A)', \quad \mathcal{L}_{-1} : (0,1) \times X \mapsto L^1(0,1;\mathbb{R}^{2n}) \subset D(A)',$$
     and the operator $A$ can be extended 
     $$A_{-1} : X \rightarrow D(A)'.$$ In particular, both $A$ and $A_{-1}$ are the infinitesimal generator of $C_0$ groups of isometries $(S(t))_{t\in\mathbb{R}}$ and $(S_{-1}(t))_{t\in\mathbb{R}}$.
\end{lemma}
\begin{proof}
    The extensions of the operator $B,L$, using their pointwise definition, follow respectively from the Cauchy-Schwarz inequality and the $H^1(0,1;\mathbb{R}^{n})$ regularity of $\xi_0$. The extension of the operator $A$ is proven in \cite{tucsnak2009observation}. Next, we use the Lumer–Phillips corollary given in \cite[Theorem 3.24]{engel2000one} stating that a densely defined closed skew-adjoint operator with a domain dense in $X$ generates a $C_0$-group $(S(t))_{t\in \mathbb{R}}$ of isometries. Here, the domain $D(A)$ is dense in $X$ as it contains smooth compactly supported functions, and the operator $A$ is closed as the graph norm is equivalent to the $H^1$ norm and the continuity of the trace operator $\operatorname{tr} : H^1(0,1;\mathbb{R}^{2n})\ni y \mapsto (y(0),y(1))\in X$ assures that $D(A)$ is a closed subspace of $H(0,1;\mathbb{R}^{2n})$. Having $D(A)=D(A^*)$, the skew-adjoint property is deduced using an integration by parts with $y,z\in D(A)$ \begin{equation}
        \begin{aligned} \langle Ay,z\rangle_X &=  \bigg[ \bigg\langle \begin{pmatrix}
        I^{-1/2}H^{1/2}y_2 \\ H^{1/2}I^{-1/2} y_1
    \end{pmatrix}, \begin{pmatrix}
        z_1\\z_2
    \end{pmatrix} \bigg\rangle \bigg]_{x=0}^{x=1}-\langle y,Az\rangle_X \\
    &=\langle y,(-A)z\rangle_X.\end{aligned}\end{equation}

\end{proof}
To keep notations simple, we will use the same notation for the operators $A,S,\mathcal{B}, \mathcal{L}$ and their extensions $A_{-1},S_{-1},\mathcal{B}_{-1},\mathcal{L}_{-1}$.


\subsection{Main results}
In this section, we define mild and strong solutions of \eqref{eq: Cauchy problem} and present the existence results. In particular, all the proofs are postponed to the next section. 

\begin{definition}[Mild and strong solutions] 
Let $y^0$ an element of $X$ (resp. of $D(A)$) and $T>0$.  We say that $y \in \mathscr{C}^1([0,T);D(A)')\cap \mathscr{C}^0([0,T);X)$
(resp. $y \in \mathscr{C}^1([0,T);X)\cap \mathscr{C}^0([0,T);D(A))$) is a \emph{mild (resp. strong) solution} of \eqref{eq: Cauchy problem} if it satisfies  for all $t\in[0,T]$
\begin{equation}\label{eq:expression strong solution}
        y(t) = S(t)y^0 + \int_0^tS(t-s) \big( \mathcal{B}(y(s),y(s)) + \mathcal{L}y(s) \big) ds.
    \end{equation}
where $S$ is defined in \ref{lemma:Operator S}.
\end{definition}

\begin{remark}
 For mild solutions, the integral in~\eqref{eq:expression strong solution} is taken in the functional space $D(A)'$ as both $\mathcal{B},\mathcal{L}$ map into $D(A)'$ and $S_{-1} : D(A)' \rightarrow D(A)'$.   A strong solution does satisfy that equation in the classical sense, i.e, for all time $t\in[0,T]$, $\dot{y}(t)=Ay(t) + \mathcal{B}(y(t),y(t))+\mathcal{L}y(t)$ in $X$.
\end{remark}
\begin{remark}
A mild solution $y\in \mathscr{C}^1([0,T);D(A)')\cap \mathscr{C}^0([0,T);X)$ is a \emph{weak solution} of \eqref{eq:Equation Cosserat forme intro} in the sense that for all test functions $(\phi,\varphi)\in (\mathscr{C}^1([0,T]\times (0,1); \mathbb{R}^{n}))^2$ such that $\varphi(\cdot,0)=\varphi(\cdot,1)=0$, it satisfies 
  \begin{equation}\label{eq:weak 1}
\int_0^T \int_0^1 \langle \Lambda, \partial_x \phi + \operatorname{ad}_\xi \phi \rangle - \langle I\eta, \partial_t\phi+\operatorname{ad}_\eta\phi \rangle\, dx\, dt = \int_0^1  \langle I\eta^0(x),\phi(0,x)\rangle - \langle I\eta(T,x),\phi(T,x)\rangle \,dx,\end{equation}
and   \begin{equation}\label{eq:weak 2}
\int_0^T \int_0^1 \langle \eta, \operatorname{ad}^*_{\varepsilon}\varphi +  \operatorname{ad}^*_{\xi_0}\varphi -\partial_x\varphi \rangle + \langle  \varepsilon, \partial_t \varphi \rangle\, dx\, dt = \int_0^1 \langle \varepsilon(T,x),\varphi(T,x)\rangle -\langle \varepsilon^0(x),\varphi(0,x)\rangle  \,dx.\end{equation}
Equations~\eqref{eq:weak 1}-\eqref{eq:weak 2} are recover from the integration in time of equation
$$ \frac{d}{dt}\langle y(t), v(t)\rangle_X= \langle Ay + \mathcal{B}(y,y)+\mathcal{L}y,v(t) \rangle_{D(A)',D(A)} + \langle y(t),\partial_t v(t) \rangle_X$$ where $y(t):= (I^{1/2} \eta(t,\cdot) , H^{1/2} \varepsilon(t,\cdot))\in X$ and $v(t):=(I^{1/2}\phi,H^{-1/2}\varphi)(t,\cdot)\in D(A)$ for all $t\in[0,T]$.
\end{remark}
First, we state the existence and uniqueness of mild solutions of \eqref{eq: Cauchy problem}.
\begin{theorem}\label{thr : weak}
     For any $y^0\in X$ and $T>0$, there exists a unique mild solution $y\in \mathscr{C}^1([0,T];D(A)')\cap \mathscr{C}^0([0,T];X)$ of \eqref{eq: Cauchy problem} such that $\mathcal{B}(y,y) + \mathcal{L}y\in L^1((0,T;X)$. In particular, it satisfies for all $t\in [0,T]$ the following equation
     $$ \lVert y(t) \rVert_X = \lVert y^0 \rVert_X.$$ 
\end{theorem}
Next, we state the existence of strong solution of \eqref{eq: Cauchy problem}.
\begin{theorem}\label{thr : strong k=0}
     For any $y^0\in D(A)$ and $T>0$, there exists a unique strong solution $y\in \mathscr{C}^1([0,T);X\cap \mathscr{C}^0([0,T);D(A))$ of \eqref{eq: Cauchy problem}. In particular, it satisfies for all $t\in [0,T]$ the following equation
     $$ \lVert y(t) \rVert_X = \lVert y^0 \rVert_X.$$ 
\end{theorem}
More generally, strong solutions have the same regularity at each time as their initial condition as long as they satisfy the following compatibility conditions:
\begin{definition}[Compatibility conditions]\label{def:compatibility conditions}
    Let $T>0$, $k\in \mathbb{N}^*$, $\xi_0\in W^{k-1,\infty}(0,1)$. We say that $y^0\in H^k(0,1)$ satisfies the compatibility conditions at order $k$ the sequence $(y^0_i)_{i\in \llbracket 0,k-1\rrbracket}$ defined recursively by 
    \begin{equation}\label{def:compa}
        \begin{cases}
            y^0_0=y^0\\
            y^0_{i+1}=D\partial_x y^0_i + \mathcal{L}y^0_i + \sum_{j=0}^i\binom{i}{j}\mathcal{B}(y^0_j,y^0_{i-j}), \quad \forall i\in \llbracket0,k-2\rrbracket.
        \end{cases}
    \end{equation}
 with $A$ defined in \eqref{def:A} and $\mathcal{L},\mathcal{B}$ defined \eqref{def:mathcal B L}, satisfies, for all $i\in \llbracket 0,k-1\rrbracket.$ 
 $$y^0_i\in D(A). $$
\end{definition}
\begin{theorem} \label{thr : strong k>0} Let $k\in \mathbb{N}^*$, $T>0$ and $y^0\in X$.
Assume that $y^0$ satisfies the compatibility condition at order $k$. There exists a unique strong solution $y\in \mathscr{C}^1([0,T);H^{k-1}(0,1;\mathbb{R}^{2n})) \cap \mathscr{C}^0([0,T);H^k(0,1;\mathbb{R}^{2n}))$ of \eqref{eq: Cauchy problem}. In particular, it satisfies for all $t\in [0,T]$ the following equation
     $$ \lVert y(t) \rVert = \lVert y^0 \rVert.$$ 
\end{theorem}
\begin{remark}
    Theorem~\ref{thr : strong k=0} is the special case of Theorem~\ref {thr : strong k>0} with $k=1$, since $y^0\in X$ satisfies the compatibility condition of order $k=1$ if and only if $y^0\in D(A)$.
\end{remark}
\section{Proof of the theorems}
As explained in the introduction, the main difficulty in this paper is to establish the global (in time) well-posedness of equation~\eqref{eq: Cauchy problem}. Using the Banach fixed-point theorem in the space $\mathscr{C}^0([0,T];D(A))$ without a suitable a priori bound on the $H^1$ norm does not assure the long-time existence. On the other hand, working with the functional space $\mathscr{C}^0([0, T]; X)$ seems to be difficult, as the map $F$ does not map from $X$ to $X$ due to the products appearing in its expression taking values in $L^1(0,1;\mathbb{R}^{2n})$. The key idea to solve this problem, originating from two Tartar unpublished papers \cite{tartar1981some,bianchini2020revisitation}, is to use the \emph{null condition} presented in \cite{klainerman1986null}. This algebraic condition turns out to be satisfied for the Cosserat-Poincaré equation~\eqref{eq: Cauchy problem} and it gives a good estimate, presented in Lemma~\ref{lemma:quadratic estimate}, of the quadratic term. In particular, it allows one to prove the global in time well-posedness using a Banach fixed-point argument. 

\subsection{Existence of mild solutions}
In this section, we prove that the null condition, combined with the conservation of the mechanical energy of the Cosserat beam $E(t)=\lVert y(t) \rVert_X$ assures the global well-posedness of mild solutions. 
For the rest of the subsection, we fix an arbitrary time horizon $T>0$. To prove the existence of mild and strong solutions, we introduce the space $V(T)$ corresponding to the natural space where the expression \eqref{eq:expression strong solution} belongs to.
\begin{definition}\label{def:V(T)}
 The \emph{Banach space} $V(T)$ is defined as the set
    \begin{equation}
       V(T) := \left\{ z\in \mathscr{C}^0([0,T];X) \mid \exists (z^0,F)\in X\times L^1([0,T];X), \quad  z(t) = S(t)z^0 + \int_0^tS(t-s)F(s)ds\right\}
    \end{equation}
    equipped with the norm $\lVert z \rVert_{V(T)} = \lVert z_0 \rVert_X + \lVert F \rVert_{L^1(0,T;X)}$. 
\end{definition}
In the definition of the norm, we implicitly use the following lemma
\begin{lemma}
    The map  $(z^0,F) \mapsto z(t):=S(t)z^0 + \int_0^tS(t-s)F(s)ds$ is injective.
\end{lemma}
The proof given here is based on the \cite[Lemma 7.2.1]{tanabe1975equation}.
\begin{proof}
Let us consider $(z^0,F)\in X\times L^1([0,T];X)$ such that   $z(t)=S(t)z^0 + \int_0^tS(t-s)F(s)ds=0$ for all $t\in[0,T]$. Evaluating at $t=0$, we get $z^0=0$ and $\int_0^tS(t-s)F(s)ds=0$ for all $t\in[0,T]$. Using \cite[Lemma 7.2.1]{tanabe1975equation}, we deduce from $\int_0^tS(t-s)F(s)ds=0$ for all $t\in[0,T]$ that that $F=0$. 
\end{proof}
\begin{remark} It is easy to check that $V(T)$ is a  Banach space with a continuous injection into $\mathscr{C}^0([0,T];X)$, i.e., for all $z\in V(T)$, $\lVert z \rVert_{L^\infty(X)} \leq \lVert z \rVert_{V(T)}$. 
\end{remark}
\begin{remark}
The property $\mathcal{B}(y,y)+\mathcal{L}y\in L^1(0,T;X)$ in Theorem~\ref{thr : weak} ensures that a mild solution~\eqref{eq:expression strong solution} $y$ belongs to $V(T)$. 
\end{remark}
We introduce the null condition presented in \cite{klainerman1986null}.
\begin{definition}[Null condition] Let $B : \mathbb{R}^{2n} \times \mathbb{R}^{2n} \rightarrow \mathbb{R}^{2n}$ be a bilinear symmetric map, and $D\in \mathbb{R}^{2n\times 2n}$ a diagonalisable matrix with $2n$ eigenvalue $(\lambda_i)_{i\in \llbracket 1,2n\rrbracket}$.
We say that $B$ satisfies the \emph{null condition} associated with the matrix $D$ if
$B(y,z)=0$ for every pair $(y,z)$ of eigenvectors of $D$ associated with the same eigenvalue.
\end{definition}

The basic fact for getting our results is the following.
\begin{proposition}\label{pro:B null condition} Let $D$ and $B$ defined in \eqref{def: D,Q,L}. Then $B$ 
satisfies the null condition associated with $D$.
\end{proposition}
\begin{proof}
Let $y=M^{1/2}(\eta,\varepsilon)$ be a eigenvector of $D$ associated with an eigenvalue $\lambda$. Using \eqref{def: D,Q,L} one has that 
$$H\varepsilon = \lambda I\eta, \quad \eta = \lambda\varepsilon.$$
It implies that $\operatorname{ad}^T_\eta I\eta = \operatorname{ad}^T_\varepsilon H\varepsilon$ and $[\eta,\varepsilon]=0$
and then $B(y,y)=0$. In particular, if $v\in \operatorname{Ker}(D-\lambda I_{2n})$, then by the polarization identity 
$B(y,z)= \frac{1}{2}\big(B(y+z,y+z)-B(y,y)-B(z,z))$, we deduce that $B(y,z)$ as $y+z \in \operatorname{Ker}(D-\lambda I_d)$. This concludes the proof of the null condition.

\end{proof}
The null condition satisfied by $B$ is the key property to prove the following quadratic estimate, called by Tartar~\cite{tartar2005compensation} \emph{compensated integrability}.
\begin{lemma}[Quadratic estimate]\label{lemma:quadratic estimate}
There exists $C_T>0$, with $T\mapsto C_T$  increasing,  such that for all $y,z$ in $V(T)$,
\begin{equation}
    \label{eq:qua estimate}
\lVert \mathcal{B}(y,z) \rVert_{L^2(X)} \leq C_T \lVert y \rVert_{V(T)}\lVert z\rVert_{V(T)}.
\end{equation}
\end{lemma}
Due to its length, we postpone the proof of the lemma to Annex~\ref{Annex:proof quadratic estimate}.

The quadratic estimate~\eqref{eq:qua estimate} is a fundamental inequality to establish a local solution in the state space $X$. However, to extend this local existence into a global existence, it is necessary to use the conservation of the mechanical energy presented in the following lemma.
\begin{lemma}[Mechanical energy conservation]\label{lemma:energy conservation} Let $y^0\in X$.
Assume there exists a mild solution $y$ of equation~\eqref{eq: Cauchy problem} with initial condition $y^0\in X$ such that $\mathcal{B}(y,y)+\mathcal{L}y \in L^1(0,T;X)$. Then the $L^2$ norm of $y$ is conserved for all time $t\in[0,T]$, i.e., 
    $$\lVert y(t) \rVert_{X}=\lVert y^0 \rVert_{X},\quad t\in [0,T].$$
\end{lemma}
\begin{proof}
    Let $y^0\in X$ and $y\in\mathscr{C}^0([0,T];X)$ a mild solution of equation~\eqref{eq: Cauchy problem}, i.e., that satisfies
     $$ y(t)=S(t)y^0 + \int_0^t S(t-s)\big(\mathcal{B}(y(s),y(s)) + \mathcal{L}y(s)\big)ds, \quad t\in [0,T],$$
     where $S_{-1}(t-s)\big(\mathcal{B}(y(s),y(s)) + \mathcal{L}y(s)\big)$ can be rewritten as $S(t-s)\big(\mathcal{B}(y(s),y(s)) + \mathcal{L}y(s)\big)$ since $\big( \mathcal{B}(y(s),y(s)) + \mathcal{L}y(s)\big)\in L^1([0,T];X)$.
     We define \begin{equation}w(t):=S(T-t)y(t)\in \mathscr{C}^0([0,T];X).\end{equation} More precisely, $w(t)=S(T)z^0 + \int^t_0 S(T-s)\big(\mathcal{B}(y(s),y(s)) + \mathcal{L}y(s)\big)ds \in  W^{1,1}([0,T];X)$ as  $s\mapsto S(T-s)\big( \mathcal{B}(y(s),y(s)) + \mathcal{L}y(s)\big)\in L^1([0,T];X)$.
     Then, by differentiating $w$, we obtain 
     \begin{equation}\label{eq:energy estimate dans la preuve}\begin{aligned} \frac{1}{2}\frac{d}{dt}\lVert w(t) \rVert_{X}^2 &= \langle w(t),S(T-t)\big(\mathcal{B}(y(s),y(s)) + \mathcal{L}y(s)\big)\rangle_{X}\\
     &=\langle S(T-t)y(t),S(T-t)\big(\mathcal{B}(y(s),y(s)) + \mathcal{L}y(s)\big)\rangle_{X}\\
     &=\langle y(t), \mathcal{B}(y(t),y(t)) +\mathcal{L}y(t)\rangle_{X}\\
     &=0
     \end{aligned}\end{equation}
    as, pointwise, $\langle y,B(y,y)\rangle =0$ and $\langle y,L(x)y\rangle=0$ for all $y\in \mathbb{R}^{2n}$ and $x\in(0,1)$. Then we deduce that $\lVert w(t) \rVert_{X}=\lVert w(0) \rVert_{X}$ and, using that $\lVert S(T-t)y \rVert_{X}=\lVert y \rVert_{L^2}$ for all $y\in X$, we finally conclude that $$\lVert y(t) \rVert_{L^2}=\lVert y^0 \rVert_{X},$$
     for all $t\in[0,T]$. 
\end{proof}
Using \eqref{eq:qua estimate} and the energy conservation, the proof of the local existence theorem \ref{thr : weak} follows.
\begin{proof}[Proof of Theorem \ref{thr : weak}]\label{proof: weak existence}
    Let $y^0\in X$. To prove existence, we apply the Banach fixed-point theorem on the space $V(T)$ for a small time $T_0$. Then, using Lemma~\ref{lemma:energy conservation}, we show the existence for any time $T>0$. Finally, we prove uniqueness and that the mild solution has the expected regularity. The uniqueness, in particular, proves that a mild solution is in the space $V(T)$ and satisfies, due to Lemma~\ref{lemma:quadratic estimate}, the regularity $\big( \mathcal{B}(y(s),y(s)) + \mathcal{L}y(s)\big)\in L^1([0,T];X)$.
    
\medskip
\noindent
    \textit{Step $1$ : Existence of solutions in $V(T)$.}
    
\medskip
\noindent
     We define the application 
     \begin{equation}
     \begin{aligned}
         \phi : &V(T) \rightarrow V(T)\\
         y &\mapsto S(t)y^0 + \int_0^tS(t-s)\big(\mathcal{B}(y(s),y(s)) + \mathcal{L}y(s)\big)ds
     \end{aligned}    
     \end{equation}
The application $\phi$ is well defined as $\mathcal{B}(y,y)\in L^2([0,T];X)\subset  L^1([0,T];X)$ due to Lemma~\ref{lemma:quadratic estimate}, $Ly\in L^1([0,T];X)$ as $y\in V(T) \subset \mathscr{C}^0([0,T];X)$ and $y^0\in X$. 
Considering the ball $B_R=\{y\in V(T)\mid \lVert y \lVert_{V(T)} \leq R \}$ where $R=2\lVert y^0 \rVert_{L^2}$, we can show that $\phi(B_R)\subset B_R$ for $T$ to be fixed later. Indeed, there exists $C_1$ for $z\in V(T)$
\begin{equation}\begin{aligned}\label{eq:phi de X dans X}\lVert \phi(y) \rVert_{V(T)} &= \lVert y^0 \rVert_{L^2} + \lVert \mathcal{B}(y,y) + \mathcal{L}y \rVert_{L^1(0,T;X)}\\
&\leq R/2 + C_1T \lVert y \lVert_{V(T)} + \sqrt{T} C_2 \lVert y \rVert_{V(T)}^2\\
&\leq  R/2 + C_1T R + \sqrt{T} C_T R^2
\end{aligned}\end{equation}
as $\lVert \mathcal{B}(y,y)\rVert_{L^1(0,T;X)} \leq \sqrt{T}\lVert \mathcal{B}(y,y) \rVert_{L^2(X)} \leq \sqrt{T} C_2 \lVert y \rVert_{V(T)}^2$ using lemma~\ref{lemma:quadratic estimate} and $$\lVert \mathcal{L}y\rVert_{L^1(L^2)}\leq \tilde{C}_1 \lVert y\rVert_{L^1(0,T;X)} \leq \tilde{C}_1T\lVert y\rVert_{\mathscr{C}^0(X)}\leq \tilde{C}_1 T\lVert y\rVert_{V(T)}$$ with $\tilde{C}_1=\operatorname{sup}_{\mathbb{R}}\lVert L(x) \rVert$. 
Then, taking a sufficiently small time $T$ depending only on $R$, we can define $\tilde{\phi} : B_R \rightarrow B_R$ as the restriction on the ball of $\phi$ on the ball $B_R$
and show that it is a contractive function for a sufficiently small time $T$. Indeed, let us take $y,w\in B_R$, then 
\begin{equation}
    \begin{aligned}
    \label{eq:contraction R}
        \lVert \tilde{\phi}(y)-\tilde{\phi}(w)\rVert_{V(T)}&=\lVert \mathcal{L}(y-w)\rVert_{L^1(L^2)} + \lVert \mathcal{B}(y,y) - \mathcal{B}(w,w)\rVert_{L^1(0,T;X)}\\
        &\leq  C_1 T \lVert y-w \rVert_{V(T)} +  \lVert  \mathcal{B}(y-w,y+w)\rVert_{L^1(0,T;X)}\\
        \end{aligned}
        \end{equation}
and using the quadratic estimate~\eqref{lemma:quadratic estimate}
$$ \lVert  \mathcal{B}(y-w,y+w)\rVert_{L^2(X)}\leq C_T \lVert y-w \rVert_{V(T)} \lVert y+w\rVert_{V(T)}$$
we deduce that
\begin{equation}
\label{eq:contraction R bis}
    \begin{aligned}        
     \lVert \tilde{\phi}(y)-\tilde{\phi}(w)\rVert_{V(T)}&\leq  \big(  C_1 T + C_T\sqrt{T} \lVert y +  w\rVert_{V(T)}\big) \lVert y-w \rVert_{V(T)}\\
        &\leq \big( C_1T + C_T\sqrt{T}2R\big) \lVert y-w \rVert_{V(T)}.
    \end{aligned}
\end{equation}

Hence, as $\lim_{T\to 0}\big( C_1T + C_T\sqrt{T}2R\big)=0 $, for a sufficiently small time $T=T_R$, the application $\tilde{\phi}$ is a contraction. As the ball $B_R$ is a complete metric space and $\tilde{\phi}$ is a contraction, we deduce using the Banach fixed-point theorem the existence of a fixed point $y\in B_R$ on the interval $[0, T_R]$ where $T_R$ only depends on the matrices $I$ and $H$, the quantity $\tilde{C}_1=\operatorname{sup}_{\mathbb{R}}\lVert L(x) \rVert$ and the constant $R=2\lVert y^0 \rVert_{L^2}$. Then, using Lemma~\ref{lemma:energy conservation}, we obtain the equality 
$$
\lVert y(T_R) \rVert_{L^2}=\lVert y^0\rVert_{L^2}=\frac{R}2. 
$$
Therefore, by iterating the fixed point argument on time intervals of length $T_R$, we prove that the solution $z$ extends on any interval $[0, T]$.  

\medskip
\noindent
\textit{Step $2$ : Regularity of the solutions.}

\medskip
\noindent
Let us now prove that the fix point $y\in V(T) \subset \mathscr{C}^0([0,T];X)$ is also in the space $\mathscr{C}^1([0,T];D(A)')$. Given that $y$ satisfies 
$$ z(t) = S(t) y^0 + \int_0^tS_{-1}(t-s) \big(\mathcal{B}(y,y) + \mathcal{L}y\big) \,ds, $$
it is sufficient to prove that $S(t) y^0 \in  \mathscr{C}^1([0,T];D(A)') $ and $\mathcal{B}(y,y) + \mathcal{L} y\in \mathscr{C}^0([0,T];D(A)')$. First, we have $S(t) y^0 \in  \mathscr{C}^1([0,T];D(A)')$ as $S$ can be extended to an operator $S_{-1} : D(A)'\rightarrow D(A)'$ such that $\frac{d}{dt}(S_{-1}(t)y^0)=A_{-1}S(t)y^0=S(t)A_{-1}y^0$ in $D(A)'$. 
As $y\mapsto \mathcal{L}y$ is a linear map and $(z,y)\mapsto \mathcal{B}(z,y)$ is a bilinear map, we obtain that  $L y\in \mathscr{C}^0([0,T];X)$ and $ \mathcal{B}(y,y) \in \mathscr{C}^0([0,T];L^1(0,1;\mathbb{R}^{2n}))$ for any $y\in \mathscr{C}^0([0,T];X)$. Therefore, using that $D(A)$ continuously injects into $X$ and $L^{\infty}(\mathbb{R};\mathbb{R}^{2n}))$, we deduce that $X$ and $L^1(0,1;\mathbb{R}^{2n}))\subset \big( L^{\infty}(\mathbb{R};\mathbb{R}^{2n}))\big)'$ admits continuous injection in $D(A)'$ and that $\mathcal{B}(y,y) + \mathcal{L}y\in \mathscr{C}^0([0,T];D(A)')$.

\medskip
\noindent
\textit{Step $3$ : Uniqueness of solutions in $\mathscr{C}^0([0,T];X)$.}

\medskip
\noindent
Finally, we prove the uniqueness of the solution. Taking $y\in V(T)$ and $z\in \mathscr{C}^0([0,T];X)\cap \mathscr{C}^1([0,T];D(A)')$ two mild solutions with the initial condition $y_0\in X$, we want to prove that $w := z-y$ is equal to zero on an interval $[0,\tau]$ with $\tau \in (0,T]$.
In particular, $w$ satisfies for all time $t\in[0,T]$ 
\begin{equation}
    w(t)=\int_0^t S_{-1}(t-s) \big(2\mathcal{B}(y(s),w(s)) + \mathcal{B}(w(s),w(s)) + \mathcal{L}(w(s)) \big) ds.
\end{equation}
where $2\mathcal{B}(y(s),w(s)) + \mathcal{B}(w(s),w(s)) + \mathcal{L}(w(s)) \in L^1(0,1;\mathbb{R}^{2n})$ for all $s\in[0,T]$.
We can now define the quantity for all $\tau\in [0,T]$  
\begin{equation}\label{def:alpha}\alpha(\tau)=  \lVert 2\mathcal{B}(y,w) + \mathcal{B}(w,w) + \mathcal{L}(w) \rVert_{L^1((0,\tau)\times(0,1))}\end{equation}
which satisfies 
\begin{equation}
    \alpha(\tau) \leq  2\lVert \mathcal{B}(y,w)  \rVert_{L^1((0,\tau)\times(0,1))} +  \lVert  \mathcal{B}(w,w)\rVert_{L^1((0,\tau)\times(0,1)} +  \lVert  \mathcal{L}(w) \rVert_{L^1((0,\tau)\times(0,1))}
\end{equation}
and simplifies to 
\begin{equation}
    \alpha(\tau) \leq  2 C_\tau \sqrt{\tau}\big( \lVert y^0 \rVert_X + \lVert \mathcal{B}(y,y) + \mathcal{L}y\rVert_{L^1(0;\tau;X)}\big) \alpha(\tau)+  C_\tau (\alpha(\tau))^2 +  C_L \tau \lVert w \rVert_{C^0(L^1)}
\end{equation}
using the inequality~\eqref{eq:quadratic estimate L^1/L^2} in Annex~\ref{Annex:proof quadratic estimate} as $y\in V(T)$. Using Cauchy-Schwarz inequality and the triangular inequality $\lVert w \rVert_{C^0(L^1)}\leq \alpha(\tau) $, we deduce that 
\begin{equation}\begin{aligned}
    \alpha(\tau) &\leq  2 C_\tau \sqrt{\tau} \lVert y\rVert_{V(\tau)} \alpha(\tau)+  C_\tau (\alpha(t))^2 +  C_L \tau \alpha(\tau)\\
    &\leq \big(  2 C_\tau \sqrt{\tau} \lVert y\rVert_{V(\tau)} +  C_\tau (\alpha(\tau)) +  C_L \tau\big) \alpha(\tau)
    \end{aligned}
\end{equation}
As by definition, $\lim\limits_{\tau\to0}\alpha(\tau)=0$ and $\lim\limits_{\tau\to0}\lVert y \rVert_{V(\tau)}=\lVert y^0\rVert_X$, we deduce that $$ 2 C_\tau \sqrt{\tau} \lVert y\rVert_{V(\tau)} +  C_\tau (\alpha(\tau) + C_L\tau <1$$ for a sufficiently small $\tau_0\in [0,T]$. Assuming $\alpha(\tau)\neq0$, we obtain the contradiction 
$$ 1 \leq 2 C_{\tau_0} \sqrt{\tau_0} \lVert y\rVert_{V(\tau_0)} +  C_\tau \alpha(\tau_0) + C_L\tau_0< 1$$
proving that $\alpha=0$ on $[0,\tau_0]$. By iterating the argument on new intervals, we extend the closed property that $\alpha=0$ on $[0,T]$. This concludes the proof as for all $t\in[0,T]$, $\lVert w(t)\rVert_{L^1(0,1;\mathbb{R}^{2n})} \leq \alpha(t)=0$.

\end{proof}

\subsection{Existence of strong solutions}
In this section, we prove the existence of strong solutions. Then we prove that the strong solutions conserve the regularity of the initial conditions, as long as they satisfy the compatibility condition~\ref{def:compatibility conditions}, i.e. if $y^0\in H^k(0,1;\mathbb{R}^{2n})$ then the solution $y$ lies in $\mathscr{C}^0([0,T];H^k(0,1;\mathbb{R}^{2n}))$.
We start by proving some general lemmas useful for the estimations of the proof of Theorem~\ref{thr : strong k=0}.
\begin{lemma}\label{Lemma : limite translation dans V(T)}
    Let $z\in V(T)$. Then for $T'<T$ and $h\in (0,T-T')$, we have $z(\cdot+h) \underset{h\to 0}{\longrightarrow} z$ in $V(T')$. 
\end{lemma}
\begin{proof}
Let $z\in V(T)$, $0<T'<T$, $t\in [0,T']$ and $h\in (0,T-T')$. By definition of $V(T)$, there exist $(z^0,F)\in X\times L^1([0,T];X)$ such that
 \begin{equation}
     \begin{aligned}\label{eq:reformulation z(t+h)}z(t+h)&=S(t+h)z^0 + \int_0^{t+h}S(t+h-s)F(s)ds.\end{aligned}\end{equation} 
Then follows
 \begin{equation}
     S(t)z(h) = S(t+h)z^0 + \int_0^h S(t+h-s)F(s)ds, \end{equation}and \begin{equation}
    \int_0^tS(t-s)F(s+h)ds = \int_h^{t+h}S(t+h-s)F(s)ds,
 \end{equation} that allows to rewrite \eqref{eq:reformulation z(t+h)} in the following form
 \begin{equation}\label{eq:limite y(t+h)}
     z(t+h)=S(t)z(h)  + \int_0^{t}S(t-s)F(s+h)ds,
 \end{equation}
 and obtain the following equality 
 \begin{equation}\label{eq:5a}\lVert z(\cdot+h) - z(\cdot) \rVert_{V(T')} = \lVert z(h) - z^0 \rVert_{X} + \lVert F(\cdot + h) - F(\cdot) \lVert_{L^1([0,T'];X)}.\end{equation}
From this equality, we deduce that \begin{equation}\label{eq:limit z_h}\lVert z(h+\cdot) - z(\cdot) \rVert_{V(T')}\underset{h\to 0}{\longrightarrow}0\end{equation} as $z(0)=z^0$, $z$ is in $V(T) \subset \mathscr{C}^0([0,T'];X)$ and the translation is continuous in $L^1(0,T';X)$. 
\end{proof}
Using this lemma, we prove the following result
\begin{lemma}\label{Lemma : limit CI} Let $T'<T$, $y^0\in D(A)$ and $y\in V(T)$ be the mild solution of equation~\eqref{eq: Cauchy problem}.
\begin{equation}\label{eq:1alemma}
     y(t) =S(t)y^0 + \int_0^tS(t-s)(\mathcal{B}(y,y) + \mathcal{L}y) ds.
\end{equation} For all $h\in (0,T-T')$, we define \begin{equation}\label{eq:qhlemma}q_h:= \frac{y(\cdot+h)-y}{h}\in V(T').\end{equation} 
Then the function $q_h$ satisfies \begin{equation}\lim_{h\to 0}q_h(0)=y_1^0,\quad \text{ in } X,\end{equation}
    where \begin{equation}\label{eq:y0}y_1^0:=Ay^0 + \mathcal{B}(y^0,y^0) + \mathcal{L}y^0\in X.\end{equation}
    and
    \begin{equation}\label{eq:qlemma}
       \lim_{h\to 0} q_h = q \quad \text{ in } V(T'),
    \end{equation}
    where $q\in V(T')$ is defined as the fixed point  \begin{equation}
    q(t)= S(t)y_1^0 + \int_0^tS(t-s)\big( 2\mathcal{B}(y(s),q(s)) + \mathcal{L}q(s)\big)ds.
\end{equation} In particular, $ y\in \mathscr{C}^1([0,T'];X)$ and $\partial_t y = q$.
\end{lemma}
\begin{proof}Let $T'<T$, $y^0\in D(A)$ and $y\in V(T)$ the mild solution of equation~\eqref{eq: Cauchy problem}. We define $q_h$ and $q$ as in equation~\eqref{eq:qhlemma} and ~\eqref{eq:qlemma}. 
Before presenting the steps of the proof, we remark that 
for any given $y\in V(T)$, the function $q\in V(T')$ exists, as it is the fixed point of the map $$\begin{aligned}
    \Phi :  &V(T') \rightarrow  V(T')\\
    &q \mapsto \big( t\mapsto   S(t)y_1^0 + \int_0^tS(t-s)\big( 2\mathcal{B}(y(s),q(s)) + \mathcal{L}q(s)\big)ds \big).
\end{aligned}$$ 
Indeed, $\Phi$ is contractive for a sufficiently small time $T':=T_0$ such that $$ ( 2C_2\sqrt{T_0}\lVert y\rVert_{V(T)}+C_1 T_0 ) \leq  1/2,$$ as for all $q^1,q^2\in V(T')$, it satisfies, using the quadratic estimate as in \eqref{eq:contraction R}, the inequality \begin{equation}\begin{aligned}\rVert \Phi(q^1) - \Phi(q^2) \rVert_{V(T_0)}& \leq 2C_2\sqrt{T_0} \lVert q^1 - q^2 \rVert_{V(T_0)}\lVert y\rVert_{V(T_0)}+C_1 T_0 \lVert q^1 - q^2 \rVert_{V(T_0)} \\
&\leq ( 2C_2\sqrt{T_0}\lVert y\rVert_{V(T)}+C_1 T_0 )\lVert q^1 - q^2 \rVert_{V(T_0)}\\
&\leq \frac{1}{2} \lVert q^1 - q^2 \rVert_{V(T_0)}.\end{aligned}\end{equation}
In particular, as the previous argument can be iterated on intervals of length $T_0>0$, $q$ can be defined on any interval $[0,T']$. 

We divide the proof into $3$ steps. First, we prove that $\lim_{h\to 0} q_h(0) = y_1^0 $ in $X$. Then, using this first step, we show that $\lim_{h\to 0} q_h = q $ in $V(T')$, and we conclude in the last step that $q = \partial_t y \in V(T')$. 

\medskip
\noindent
\textit{First step : $q_h(0)$ tends toward $ y_1^0 $ in $X$.}

\medskip
\noindent

Recalling that $y^0\in D(A)$, the function $g(\cdot)=S(-\cdot)y^0$ satisfies, for all $t\in[0,T']$, $g'(t)=-Ag(t)$ (where the derivative is taken in $X$) and can be integrated into the form 
\begin{equation}\label{eq:2a}
    y^0=S(t)y^0+\int_0^tS(t-s)(-Ay^0)ds.
\end{equation}
By defining, for all $t\in[0,T']$, $r(t):=y(t)-y^0$ and subtracting equations~\eqref{eq:1alemma} and \eqref{eq:2a}, we obtain, for all $t\in[0,T'],$ 
\begin{equation}\label{eq:3a}
    r(t) = \int_0^t S(t-s) \big( y_1^0 + \mathcal{B}(y+y^0,r)+\mathcal{L}r\big)ds.
\end{equation}
We want to prove that $q_h(0)=\frac{r(h)}{h}\underset{h\to0}{\longrightarrow} y_1^0$ in $X$. To do so, we first prove that $\lVert r \rVert_{V(t)}=\underset{t \to 0}{O}(t)$. Using Cauchy Schwarz inequality, the quadratic estimate~\eqref{eq:qua estimate} and the fact that $V(T')$ injects continuously into $\mathscr{C}^0([0,T'];X)$, we deduce that for all $t\in [0,T']$
\begin{equation}
    \begin{aligned}
    \label{eq:4a}
        \lVert r \rVert_{V(t)} &= \lVert y_1^0 + \mathcal{B}(y+y^0,r)+\mathcal{L}r\rVert_{L^1(0,t;X)}\\
        &\leq t \lVert y_1^0 \rVert_{X} + C_1 t \lVert r \rVert_{V(t)} + C_2\sqrt{t}\lVert y + y^0 \rVert_{V(t)}\lVert r \rVert_{V(t)}\\
        &\leq t \lVert y_1^0 \rVert_{X}  + \epsilon(t) \lVert r \rVert_{V(t)}
    \end{aligned}
\end{equation}
with $C_1,C_2>0$ independent of $t$ and $\epsilon(t)= C_1 t+C_2\sqrt{t}\lVert y + y^0 \rVert_{V(t)}$. The quantity  $\lVert y + y^0 \rVert_{V(t)}$ being bounded in $t\in[0,T']$ as $\lVert y + y^0 \rVert_{V(t)}\leq \lVert y + y^0 \rVert_{V(T')}$, we deduce that $\epsilon(t)\leq1/2$ for any $t\in[0,T_0]$ with a sufficiently small $T_0\in (0,T']$. Hence, for sufficiently small time $t\leq T_0$, \eqref{eq:4a} yields to  $ \lVert r \rVert_{V(t)} \leq 2t \lVert y_1^0 \rVert_{X}$.
Thus we deduce that $\lVert r \rVert_{V(t)} = \underset{t \to 0}{O}(t)$. Moreover, using the  same estimations than in \eqref{eq:4a}, we obtain the estimation, for all $h\in (0,T')$ sufficiently small,
\begin{equation}\begin{aligned} \int_0^h \lVert \mathcal{B}(y+y^0,r) + \mathcal{L}r\rVert_{X}& ds\leq \sqrt{h} \lVert  \mathcal{B}(y+y^0,r)\rVert_{L^2((0,h)\times(0,1))} +C_1 h \lVert r \rVert_{V(h)}\\
&\leq C_2\sqrt{h} \lVert y+y^0 \rVert_{V(h)}  \lVert r \rVert_{V(h)} + h C_1\lVert r \rVert_{V(h)},\end{aligned}\end{equation}
that yields, as $\lVert r \rVert_{V(h)} = \underset{h \to 0}{O}(h)$, \begin{equation}\label{eq: estimtation rh}  \int_0^h \lVert \mathcal{B}(y+y^0,r) + \mathcal{L}r\rVert_{X}ds=\underset{h \to 0}{o}(h).\end{equation}
Thus, using equation~\eqref{eq:3a} evaluated at $t=h\in (0,T-T')$ and divided by $h$ and estimation~\eqref{eq: estimtation rh}, it follows that 
$$ q_h(0)= \frac{r(h)}{h}= \frac{y(h) - y^0}{h}= \frac{1}{h}\int_0^h S(h-s) y_1^0 ds + o_{X}(1).$$ Therefore, as $S(h) y_1^0 $ tends toward $y_1^0$ in $X$, we deduce that 
\begin{equation}\label{eq:6a}\lim_{h\to 0} q_h(0)= y_1^0 \quad \text{ in } X.\end{equation}

\medskip
\noindent
\textit{Second step : $q_h$ tends toward $ q $ in $V(T')$.}

\medskip
\noindent
Using the definition \eqref{eq:qlemma} and \eqref{eq:qhlemma}, the quadratic estimate \eqref{eq:qua estimate} and the continuous injection $V(T')$ into $\mathscr{C}^0([0,T'];X)$, we have the  following inequalities 
\begin{equation}
    \begin{aligned}
    \label{eq:estimation serie q_h}
        \lVert q_h - q \rVert_{V(T')}=& \lVert q_h(0) - y_1^0 \rVert_{X} +  \lVert \mathcal{B}(y(\cdot +h) + y, q_h) - 2\mathcal{B}(y,q) + \mathcal{L}(q_h - q) \rVert_{L^1(X)} \\
        \leq& \lVert q_h(0) - y_1^0 \rVert_{X} + \lVert \mathcal{B}(y(\cdot +h) - y, q_h) - 2\mathcal{B}(y,q-q_h) \rVert_{L^1(X)} + C_1 T'  \lVert q_h - q \rVert_{V(T')} \\
        \leq& \lVert q_h(0) - y_1^0 \rVert_{X} + C_2\sqrt{T'} \lVert y(\cdot+h) - y \rVert_{V(T')} (\lVert q_h - q \rVert_{V(T')} + \lVert q \rVert_{V(T')}  )\\
        &+ 2C_2\sqrt{T'} \lVert q_h - q \rVert_{V(T')} \lVert y \rVert_{V(T')} + C_1 T'  \lVert q_h - q \rVert_{V(T')}\\
        \leq& \lVert q_h(0) - y_1^0 \rVert_{X} +  C_2\sqrt{T'} \lVert q \rVert_{V(T')}\lVert y(\cdot+h) - y \rVert_{V(T')} + \epsilon(T') \lVert q_h - q \rVert_{V(T')}. 
    \end{aligned}
\end{equation}
where $\epsilon(t):= C_2\sqrt{t} \lVert y(\cdot+h) - y \rVert_{V(t)}+2C_2\sqrt{t}\lVert y \rVert_{V(t)}+C_1t$ for all $t\in [0,T']$.
Hence, as the limit~\eqref{eq:limit z_h} stand true for $y\in V(T')$, for a sufficiently small time $T_0$ independent of $h\in (0,T-T')$, we have for all time $t\in [0,T_0]$ the inequality 
$$\epsilon(t)= C_2\sqrt{t} \lVert y(\cdot+h) - y \rVert_{V(t)}+2C_2\sqrt{t}\lVert y \rVert_{V(t)}+C_1t\leq 1/2.$$
The independence of $T_0$ with $h\in(0,T-T')$ is due  to the  uniform bound in $h\in (0,T-T')$ of $\lVert y(\cdot+h) - y \rVert_{V(t)}$ as, for  $G:=\mathcal{B}(y,y)+\mathcal{L}y\in L^1([0,T];X)$, 
$$\begin{aligned}\lVert y(\cdot+h) - y \rVert_{V(T')}&\leq \lVert y(\cdot+h)  \rVert_{V(T')} + \lVert y \rVert_{V(T')} \\
&\leq \lVert y(h) \rVert_{X} + \lVert G(\cdot + h)\rVert_{L^1([0,T'];X)} + \lVert y \rVert_{V(T')}\\
&\leq \lVert y \rVert_{C^0([0,T];X)}+\lVert G\rVert_{L^1([0,T];X)} + \lVert y \rVert_{V(T')}\\
&\leq 3\lVert y \rVert_{V(T)}.\end{aligned}$$
Therefore, the estimate~\eqref{eq:estimation serie q_h} for a time $T_0$ yields  \begin{equation}\label{eq:7a} \lVert q_h - q \rVert_{V_I(T_0)} \leq 2(\lVert q_h(0) - y_1^0 \rVert_{X} +  C_2\sqrt{T_0} \lVert q \rVert_{V_I(T_0)}\lVert y(\cdot+h) - y \rVert_{V(T_0)}).\end{equation}
The first step shows that $\lim\limits_{h\to0}\lVert q_h(0) - y_1^0 \rVert_{X}=0$ and Lemma~\ref{Lemma : limite translation dans V(T)} proves that $\lim\limits_{h\to0}\lVert y(\cdot+h) - y \rVert_{V(T_0)}=0$, therefore we deduce from equation~\eqref{eq:7a} the expected limit $$\lim_{h\to0} \lVert q_h - q \rVert_{V(T_0)}=0.$$ 

Moreover, as the time $T_0$ does not depend on $\lVert q_h(0)-y_1^0\rVert_X$, and since $\lim\limits_{h\to0}\lVert q_h(T_0) - q(T_0)\rVert_{X}=0$ (as $\lim\limits_{h\to0} \lVert q_h - q \rVert_{V_I(T_0)}$), the same argument can be used for the function $t \mapsto q_h(T_0+t)-q(T_0+t)$. By induction, we deduce that 
$$ \lim_{h\to0}  \lVert q_h - q \rVert_{V(T')}=0$$
as, by definition, $$ \lVert q_h - q \rVert_{V(T')} \leq \sum_{k=0}^{n-1}  \lVert q_h(\cdot+kT_0) - q(\cdot+kT_0) \rVert_{V_I(T_0)}+\lVert q_h(\cdot+nT_0) - q(\cdot+nT_0) \rVert_{V_I(T'-nT_0)}$$
where $n\in \mathbb{N}$ satisfies $ 0\leq T'-nT_0\leq T_0$.

\medskip
\noindent
\textit{Third step : $q$ is the time derivative of $y$.}

\medskip
\noindent

Let $\varphi\in \mathscr{C}_c^1((0,T)\times I)$ and $h\in (0,T-T')$ be sufficiently small such that $\operatorname{supp}(\varphi) \subset [0,T'-h]\times (0,1)$. We extend $\varphi$ by the value $0$ on $\mathbb{R}^2\backslash \{(0,T')\times (0,1)\}$ and we observe, after a change of variable, that
$$\int_0^{T'}\int_I q_h(t,x) \varphi(t,x) dxdt = \int_0^{T'}\int_I y(t,x) \frac{\varphi(t-h,x) - \varphi(t,x)}{h}dxdt$$
yields at limit 
$$\int_0^{T'}\int_I q(t,x) \varphi(t,x) dxdt = -\int_0^{T'}\int_I y(t,x)  \partial_t \varphi(t,x) dxdt$$
and proves that $q=\partial_ty \in V(T')\subset \mathscr{C}^0([0,T'];X)$.

\end{proof}
Using Lemma~\eqref{Lemma : limit CI}, we can show the existence of strong solutions by showing that, for initial conditions in $D(A)$, mild solutions are actually strong solutions. 

\begin{proof}[Proof of Theorem~\ref{thr : strong k=0}] 
Let $y^0\in D(A)$ and $y\in V(T)$ the mild solution of equation~\eqref{eq: Cauchy problem}.
\begin{equation}\label{eq:1a}
     y(t) =S(t)y^0 + \int_0^tS(t-s)(\mathcal{B}(y,y) + \mathcal{L}y) ds.
\end{equation} 
Using Lemma~\eqref{Lemma : limit CI}, we deduce that $y$ is time differentiable and satisfies $\partial_t y \in V(T') \subset \mathcal{C}^0([0,T'];X)$. Then, using that $y$ satisfies, in the distributional sense, the following equation  
$$ D\partial_x y = \partial_t y - \mathcal{B}(y,y) - \mathcal{L}y$$
and 
the matrix $D$ is invertible, it implies that $\partial_x y \in \mathscr{C}^0([0,T'];L^1(0,1))$ as $\partial_t y \in \mathscr{C}^0([0,T'];X)$, $Ly\in \mathscr{C}^0([0,T'];X)$ and $ \mathcal{B}(y,y)\in \mathscr{C}^0([0,T'];L^1(0,1))$.
This implies that $y\in \mathscr{C}^0([0,T'],W^{1,1}(0,1))$ and thus in $\mathscr{C}^0([0,T'],L^\infty(0,1))$ using the injection of $W^{1,1}(0,1)$ into $L^\infty(0,1)$. 

Using this new regularity, we deduce that $ \mathcal{B}(y,y)\in \mathscr{C}^0([0,T'];L^{\infty}(0,1))\subset \mathscr{C}^0([0,T'];X)$ and that $\partial_x y \in  \mathscr{C}^0([0,T'];X)$, or equivalently $y\in  \mathscr{C}^0([0,T'];H^1(0,1))$. By taking $T'$ tending toward $T$, we deduce that $y\in \mathscr{C}^0([0,T);H^1(0,1))\cap \mathscr{C}^1([0,T);X)$.
Finally, we prove that $y \in \mathscr{C}^0([0,T);D(A))$. Taking $t\in[0,T)$, we want to show that 
$$ h\mapsto \frac{S(h)y(t)-y(t)}{h} $$
admits a limit in $X$ as $h$ tends to $0$. Using that $y\in V(T)$ and equation~\eqref{eq:limite y(t+h)}, we deduce that 
$$S(h)y(t) = y(t+h) - \int_0^h S(h-s) G(s+t)ds$$
where $G=\mathcal{B}(y,y) + \mathcal{L}(y)\in \mathscr{C}^0([0,T);X)$.
This simplifies the expression 
$$\frac{S(h)y(t)-y(t)}{h} = \frac{y(t+h)-y(t)}{h}-\frac{1}{h}\int_0^h S(h-s) G(s+t)ds$$
where the first right-hand term tends toward $y'(t)$ in $X$ as $y\in \mathscr{C}^1([0,T);X)$ and the second right-hand term tends toward $F(t)\in X$ as 
$$ \lVert \frac{1}{h}\int_0^h S(h-s) G(s+t)ds - G(t) \rVert_X \leq  \sup_{s\in[t,t+h]}\lVert G(s)-G(t)\rVert_X + \sup_{s\in[0,h]}\lVert (S(s)-I)G(t)\rVert_X \underset{h\to0}{\longrightarrow} 0 $$
due to the properties of the group of isometries $(S(t))_{t\in \mathbb{R}}$ and the continuity of $G$ in $X$. In conclusion, for all $t\in[0,T)$, $y(t)\in D(A)$ as $$\frac{S(h)y(t)-y(t)}{h} \underset{h\to0}{\longrightarrow}y'(t) - F(t)$$
and $y \in \mathscr{C}^0([0,T);D(A))$ as $ y\in \mathscr{C}^0([0,T);H^1(0,1))$ and the graph norm of $D(A)$ is equivalent to the $H^1(0,1)$.
\end{proof}

We can now extend this result for more regular initial conditions $y^0\in H^k(0,1)$ where $k\geq 2$. In particular, Theorem~\ref{thr : strong k>0} is a consequence of the following proposition :

\begin{proposition}\label{pro:strong existence k}
Let $k\geq 2$, $E$ be a finite-dimensional  Euclidean space, $\tilde{D}$ be an invertible diagonalizable matrix, $\tilde{B}: E\times E \rightarrow E$ be a bilinear map and $\tilde{L}:(0,1) \times E \rightarrow E$ be $W^{k-1,\infty}$ in the first variable, linear in the second and the bilinear map. Assume 
\begin{itemize}
    \item the operator $$\begin{aligned}\tilde{A} : &D(\tilde{A})  \rightarrow \tilde{X}\\
y&\mapsto \tilde{D}\partial_x y,\end{aligned}$$ with   $\tilde{X}=L^2(0,1,E)$ and $D(\tilde{A})\subset H^1(0,1;E)$ is a subspace of $H^1(0,1;E)$, generates an unitary $C_0$ semi group $(\tilde{S}(t))_{t\in\mathbb{R}}$.
\item the bilinear symetric operator $\mathcal{\tilde{B}}(y,z)(\cdot):=\tilde{B}(y(\cdot),z(\cdot))$ satisfies 
\begin{equation}\label{eq:recurence pro} \lVert \mathcal{\tilde{B}}(y,z)\rVert_{L^2(\tilde{X})} \leq C_T \lVert y \rVert_{\tilde{V}(T)} \lVert z \rVert_{\tilde{V}(T)}, \quad \forall y,z\in \tilde{V}(T)\end{equation}
for $C_T$ a positive constant depending only on $T$ and $\tilde{V}(T)$ defined as the Banach space 
$$\tilde{V}(T)=\{ y\in \mathscr{C}^0([0,T];\tilde{X}) \mid \exists (y^0,F)\in \tilde{X}\times L^1([0,T];\tilde{X}), \quad y(t)= \tilde{S}(t)y^0+\int_0^tS(t-s)F(s)ds\},$$ 
equipped with the norm 
$$\lVert y \rVert_{\tilde{V}(T)}=\lVert y^0 \rVert_{\tilde{X}} + \lVert F \rVert_{L^1(\tilde{X})}.$$
\item there exists a map $y\in \tilde{V}(T)$ such as 
$$ y(t) =\tilde{S}(t)y^0 + \int_0^t\tilde{S}(t-s)(\mathcal{\tilde{B}}(y,y) + \mathcal{\tilde{L}}y) ds$$
with $y^0\in H^k(0,1;E)$ such that the sequence $(y_i^0)_{i\in \llbracket0,k-1\rrbracket}$ defined as
    \begin{equation}\label{def:compa recu k}
        \begin{cases}
            y^0_0=y^0\\
            y^0_{i+1}=\tilde{A} y^0_i + \mathcal{\tilde{L}}y^0_i + \sum_{j=0}^i\binom{i}{j}\mathcal{\tilde{B}}(y^0_j,y^0_{i-j}), \quad \forall i\in \llbracket0,k-2\rrbracket,
        \end{cases}
    \end{equation}
where $\mathcal{\tilde{L}}(y):=\tilde{L}(x,y(x))$ for all $x\in (0,1)$, is in $D(A)$ for all $i\in \llbracket0,k-1\rrbracket$. 
\end{itemize}
Then $y\in \mathscr{C}^0([0,T);H^k(0,1))\cap \mathscr{C}^1([0,T);H^{k-1}(0,1))$.
\end{proposition}

\begin{proof}[Proof of proposition~\ref{pro:strong existence k}]
Let us prove the following proposition by induction on $k\geq 1$. 

\medskip
\noindent
\textit{Step 1: Case $k=1$.}
\medskip
\noindent

The case $k=1$ follows from the proof of Theorem~\ref{thr : strong k=0}, which applies to the
present abstract setting. Indeed, that proof uses only the group of isometries generated by $\tilde A$, the quadratic estimate~\eqref{eq:recurence pro} on $\mathcal{\tilde{B}}$, the boundedness of $\tilde{\mathcal L}$, and the invertibility of $\tilde D$.

\medskip
\noindent
\textit{Step 2: From $k-1$ to $k$.}
\medskip
\noindent

Assuming that Proposition~\ref {pro:strong existence k} holds at the rank $k-1$ where $k\geq 2$, we want to prove that it still holds at the rank $k$. Let $E$ be a finite-dimensional  Euclidean space, $\tilde{D}$ be an invertible diagonalizable matrix, $\tilde{B}: E\times E \rightarrow E$ be a bilinear map, and  $\tilde{L}:(0,1) \times E \rightarrow E$ be in $W^{k-1,\infty}$ in the first variable, linear in the second. Let $y^0\in H^k(0,1)$ satisfying that $y_i^0 \in D(\tilde{A})$ for all $i\in \llbracket 0,k-1\rrbracket$, where $(y_i^0)$ is defined in~\eqref{def:compa recu k} and $y\in \tilde{V}(T)$ satisfying, for time $t\in[0,T)$
\begin{equation}\label{eq:Y1} y(t) =\tilde{S}(t)y^0 + \int_0^t\tilde{S}(t-s)(\mathcal{\tilde{B}}(y,y) + \mathcal{\tilde{L}}y) ds\end{equation}
As the proposition is satisfied for $k=1$, we deduce that $y\in \mathscr{C}^1([0,T);\tilde{X})$ and that $\partial_t y \in \tilde{V}(T)$ satisfies for all $t\in[0,T)$
\begin{equation}\label{eq:Y2}
    \partial_t y (t)= \tilde{S}(t)y_1^0 + \int_0^t\tilde{S}(t-s)\big( 2\mathcal{\tilde{B}}(y(s),\partial_t y (s)) + \mathcal{\tilde{L}}\partial_t y (s)\big)ds.
\end{equation}
with $y_1^0=Ay^0 + \mathcal{\tilde{B}}(y^0,y^0) + \mathcal{\tilde{L}}y^0\in H^{k-1}(0,1)$ as $1\leq k-1$. For the regularity $V(T)$ of $\partial_t y$, one can refer to the proof of Lemma~\ref{Lemma : limit CI}.

Defining the product space $\bar{X}:=\tilde{X}\times \tilde{X}$ and $D(\bar{A}):=D(\tilde{A})\times D(\tilde{A})$, we introduce the new function $$Y=\begin{pmatrix}
    y\\ \partial_t y
\end{pmatrix} \in \mathscr{C}^0([0,T);\bar{X})$$ that satisfies, given~\eqref{eq:Y1} and \eqref{eq:Y2}, for all $t\in[0,T)$
\begin{equation}
\label{eq:4}
  Y(t)= \bar{S}(t)Y^0 + \int_0^t \bar{S}(t-s) \big( \mathcal{\bar{B}}(Y,Y) + \mathcal{\bar{L}}Y \big) ds.
\end{equation}
where $Y^0=(y^0,y_1^0)\in H^{k-1}(0,1)$, $\bar{S}(t)Y=(\tilde{S}(t)Y_1,\tilde{S}(t)Y_2)$ for all $Y=(Y_1,Y_2)\in \bar{X}$ and $t\in [0,T)$ is the $C_0$ semi group generated by the operator $$\begin{aligned}\bar{A} &: D(\bar{A}) \rightarrow \bar{X}\\
&Y \mapsto\begin{pmatrix}
    \tilde{A} &0 \\
    0 & \tilde{A}
\end{pmatrix}\begin{pmatrix}
    Y_1 \\Y_2
\end{pmatrix},\end{aligned}$$ and 
$$\mathcal{\bar{L}}Y=(\mathcal{\tilde{L}}Y_1,\mathcal{\tilde{L}}Y_2), \quad \mathcal{\bar{B}}(Y,Z)=\big(\mathcal{\tilde{B}}(Y_1,Z_1),\mathcal{\tilde{B}}(Y_1,Z_2)+\mathcal{\tilde{B}}(Y_2,Z_1)\big)$$ 
for all $Y=(Y_1,Y_2)\in \bar{X}$ and  $Z=(Z_1,Z_2)\in \bar{X}$. 
We remark that $\mathcal{\bar{L}}$ is still in $W^{k-1,\infty}$ in the first variable and linear in the second and $\mathcal{\bar{B}}$ satisfies a quadratic estimate of the form \eqref{eq:recurence pro} as $\mathcal{\tilde{B}}$ is assumed to satisfy  
$$\lVert \mathcal{\tilde{B}}(y,z)\rVert_{L^2(\tilde{X})} \leq C_T \lVert y \rVert_{\tilde{V}(T)} \lVert z \rVert_{\tilde{V}(T)}, \quad \forall y,z\in \tilde{V}(T).$$
To apply proposition~\ref{pro:strong existence k} at rank $k-1$ with $\bar{A},\bar{S},\mathcal{\bar{B}}$ and $\mathcal{\bar{L}}$, we need to prove that the sequence $Y^0_i=(y_i^0,y_{i+1}^0)$ satisfies  
\begin{equation}
        \begin{cases}
            Y^0_0=Y^0\\
            Y^0_{i+1}=\bar{A} Y^0_i + \mathcal{\bar{L}}Y^0_i + \sum_{j=0}^i\binom{i}{j}\mathcal{\bar{B}}(Y^0_j,Y^0_{i-j}), \quad \forall i\in \llbracket0,k-2\rrbracket,
        \end{cases}
    \end{equation} and is in $ D(\bar{A})$ for all $i\in \llbracket 0,k-3\rrbracket$. 
Using the definition of the sequence $(y_i^0)$, we get
\begin{equation}\begin{aligned}
    Y_{i+1}^0 &= \begin{pmatrix}
        y^0_{i+1} \\ y_{i+2}^0\end{pmatrix} =\begin{pmatrix}
        \tilde{A}y_i^0 + \mathcal{\tilde{L}}y_i^0 +\sum_{j=0}^i \binom{i}{j}\mathcal{\tilde{B}}(y_j^0,y_{i-j}^0) \\
        \tilde{A}y_{i+1}^0 + \mathcal{\tilde{L}}y_{i+1}^0 +\sum_{j=0}^{i+1} \binom{i+1}{j}\mathcal{\tilde{B}}(y_{j}^0,y_{i+1-j}^0)
    \end{pmatrix}
    \end{aligned}
\end{equation}
that simplifies, after using $\binom{i+1}{j}=\binom{i}{j}+\binom{i}{j-1}$, to the expression
\begin{equation}\begin{aligned}
    Y_{i+1}^0&=\begin{pmatrix}
        \tilde{A}y_i^0 + \mathcal{\tilde{L}}y_i^0 +\sum_{j=0}^i \binom{i}{j}\mathcal{\tilde{B}}(y_j^0,y_{i-j}^0) \\
        \tilde{A}y_{i+1}^0 + \mathcal{\tilde{L}}y_{i+1}^0 +\sum_{j=0}^{i} \binom{i}{j}\big(\mathcal{\tilde{B}}(y_{j}^0,y_{i+1-j}^0)+\mathcal{\tilde{B}}(y_{j+1}^0,y_{i-j}^0) \big)
    \end{pmatrix}\\
    &= \bar{A} Y^0_i + \mathcal{\bar{L}}Y^0_i + \sum_{j=0}^i\binom{i}{j}\mathcal{\bar{B}}(Y^0_j,Y^0_{i-j}), 
    \end{aligned}
\end{equation}
Moreover, as $Y_i^0=(y_i^0,y_{i+1}^0) \in D(\bar{A})$ for all $i\in \llbracket 0,k-3\rrbracket$ as $y_i^0\in D(\tilde{A})$ for $i\in \llbracket 0,k-1\rrbracket$, it finally proves the assumption of Proposition~\ref{pro:strong existence k} at rank $k-1$ are satisfied and we deduce that $$ Y=(y,\partial_t y) \in \mathscr{C}^0([0,T);H^{k-1}(0,1))\cap \mathscr{C}^1([0,T);H^{k-2}(0,1)).$$
Therefore, it implies that $y  \in \mathscr{C}^1([0,T);H^{k-1}(I;E))$ and, given that $y$ satisfies in the distributional sense 
$$ \tilde{D}\partial_x y = \partial_t y - \mathcal{\tilde{B}}(y,y) - Ly,$$
the matrix $D$ is invertible, $Ly\in H^{k-1}(0,1)$ and $H^{k-1}(0,1)$ is an algebra, we deduce that $\partial_x y \in  \mathscr{C}^0([0,T);H^{k-1}(0,1)) $ which proves Proposition~\ref{pro:strong existence k} at rank $k$ and conclude the proof by induction.
\end{proof}

\section{Annex}
\label{Annex:proof quadratic estimate}
This first quadratic estimate, called by Tartar \emph{compensated integrability}, can be proved in various cases depending on the nature of the state space \cite{tartar2005compensation}-\cite{bianchini2020revisitation}. The simplest framework to prove this inequality is the state space on the real line $\mathbb{R}$, such as $\tilde{X}=L^p(\mathbb{R},\mathbb{R}^{2n})$ with $p\in \mathbb{N}$. Indeed, in this case, there are no boundary conditions (i.e. $D(A)=W^{1,p}(\mathbb{R},\mathbb{R}^{2n})$) and the associated semigroup can be written in the form \begin{equation}\label{eq:diagonalisation S}S(t)y=(S_1(t)y_1,..S_{2n}(t)y_{2n}),\end{equation}
for $y=\sum_{i=0}^{2n}y_ib_i$ with $b_i\in \mathbb{R}^{2n}$ a basis of eigenvectors of the matrix $D\in \mathbb{R}^{2n\times 2n}$ defined in \eqref{def: D,Q,L}. 

However, this method cannot be used in the case $X=L^2(0,1,\mathbb{R}^{2n})$ as the boundary conditions couple the boundary conditions of the coordinates $y_i(\cdot)$ in the basis $(b_i)_{i\in \llbracket 1,2n\rrbracket}$ and make it impossible to recover the form \eqref{eq:diagonalisation S} as $(S(t)y)_i$ does not only depend on $y_i$. In this case, two solutions can be used to prove the quadratic estimate~\eqref{eq:qua estimate}. One consist of using the boundary condition to inject $D(A)$ into $H^1(\mathbb{T}_2,\mathbb{R}^{2n})$ where $\mathbb{T}_2:=\mathbb{R}/2\mathbb{Z}$. More precisely, one can extend any element $y=(y_1,y_2)\in X$ by even parity for $y_1$ and by odd parity for $y_2$ on $\mathbb{T}_2$. Then, as the previous boundary conditions have become periodicity conditions, the boundary conditions are now decouples and the quadratic estimate \eqref{eq:qua estimate} on $L^2(0,T;L^2(\mathbb{T}_2;\mathbb{R}^{2n}))$ can be proved using the form \eqref{eq:diagonalisation S}. Finally, Lemma~\ref{lemma:quadratic estimate} can be recovered by taking the restriction of $L^2(0,T;L^2(\mathbb{T}_2;\mathbb{R}^{2n}))$ on $L^2(0,T;X))$.
However, this first method, which involves simpler computations, requires introducing multiple notations and proving several additional lemmas. Instead, we use the second option, namely working directly on $(0,1)$ using an explicit expression of $S$. 
\begin{proof}[Proof of Lemma~\ref{lemma:quadratic estimate}]
Let $(e_i)$ be the canonical basis of $\mathbb{R}^n$. For $i\in\llbracket 1,n\rrbracket$, the vectors $b_i^+:=\frac{1}{\sqrt{2}}\begin{pmatrix}
    e_i & e_i
\end{pmatrix}^T$ and $b_i^-:=\frac{1}{\sqrt{2}}\begin{pmatrix}
    e_i & -e_i
\end{pmatrix}^T$ form an orthonormal basis of eigenvectors of the matrix $D$ of respective eigenvalues $\lambda_i:=(H^{1/2}I^{-1/2})_i$ and $-\lambda_i$. For any elements $y\in X$, $(y_1^-,...,y_n^-,y_1^+,...,y_n^+)\in (L^2(0,1;\mathbb{R}))^{2n}$ will denote the coordinates in the basis $\mathscr{B}=(b_1^-,...,b_n^-,b_1^+,...,b_n^+)$ of $\mathbb{R}^{2n}$, i.e.
\begin{equation}\label{eq:decomposition y}
y(\cdot) = \sum_{i=1}^n y_i^-(\cdot) b_i^- + \sum_{i=1}^n y_i^+(\cdot) b_i^+.\end{equation}
Taking $y=(y_1,y_2)\in D(A)$, the boundary conditions $y_2(0)=y_2(1)=0$ reads for the components $y_i^+$ and $y_i^-$ of the decomposition~\eqref{eq:decomposition y} as, for all  $i\in \llbracket 1,n\rrbracket$,
$$ y_i^+(0)=y_i^-(0), \quad y_i^+(1)=y_i^-(1). $$

\medskip
\noindent
\textit{Step 1: proving equation~\eqref{eq:qua estimate} for small time.}
\medskip
\noindent

Let $T\leq \frac{1}{\operatorname{max}_{i\in \llbracket1,n\rrbracket}\lambda_i}$, $t\in[0,T]$ and $y\in X$, using the characteristic method, the components of $S(t)y$ in the decomposition \eqref{eq:decomposition y} can be written as 
\begin{equation}\label{eq:expression explicite S-}
    (S(t)y)_i^-(x)=\begin{cases}
        y_i^-(x-\lambda_i t) \quad \text{ if } x>\lambda_it,\\
        y_i^+(\lambda_i t-x) \quad \text{ if } x<\lambda_it,
    \end{cases}
\end{equation}
and 
\begin{equation}\label{eq:expression explicite S+}
    (S(t)y)_i^+(x)=\begin{cases}
        y_i^-(2-(x+\lambda_i t)) & \text{ if } x>1-\lambda_it,\\
        y_i^+(x+\lambda_i t) & \text{ if } x< 1-\lambda_it,
    \end{cases}
\end{equation}
Let $y,z\in V(T)$ and $(y_i^+),(y_i^-),(z_i^+),(z_i^-)\in \mathscr{C}^0(0,1;L^2(0,1;\mathbb{R}))$ such that 
\begin{equation}
y(t) = \sum_{i=1}^n y_i^-(t) b_i^- + \sum_{i=1}^n y_i^+(t) b_i^+, \quad z(t) = \sum_{i=1}^n z_i^-(\cdot) b_i^- + \sum_{i=1}^n z_i^+(t,\cdot) b_i^+\end{equation}
and, due to the definition~\eqref{eq:expression explicite S-}-\eqref{eq:expression explicite S+} of $S(t)$ and the definition~\eqref{def:V(T)} of $V(T)$, satisfy, for some $F,G\in L^1(0,T;X)$ and $y^0,z^0\in X$ the equations
\begin{equation}\label{eq:expression y,z-}
    y_i^-(t)=(S(t)y^0)^-_i + \int_0^t\big(S(t-s)F(s)\big)^-_i ds, \quad    z_i^-=(S(t)z^0)^-_i + \int_0^t\big(S(t-s)G(s)\big)^-_i ds 
\end{equation}
and 
\begin{equation}\label{eq:expression y,z+}
    y_i^+(t)=(S(t)y^0)^+_i + \int_0^t\big(S(t-s)F(s)\big)^+_i ds, \quad    z_i^+=(S(t)z^0)^+_i + \int_0^t\big(S(t-s)G(s)\big)^+_i ds 
\end{equation}
First, pointwise, we use the bilinearity of $B$
\begin{equation}
    \mathcal{B}(y,z)=\sum_{i,j=1}^n y_i^+ z_j^+ B(b_i^+,b_j^+) + \sum_{i,j=1}^n y_i^- z_j^- B(b_i^-,b_j^-) + \sum_{i,j=1}^n y_i^+ z_j^- B(b_i^+,b_j^-) + \sum_{i,j=1}^n y_i^- z_j^+ B(b_i^-,b_j^+)
\end{equation}
and deduce using the null condition satisfied by $B$, i.e. $B(b_i^+,b_j^+)=B(b_i^-,b_j^-)=0$ whenever $\lambda_i = \lambda_j$, we obtain the following equation 
\begin{equation}
    \mathcal{B}(y,z)=\sum_{\substack{i,j=1\\ \lambda_i\neq\lambda_j}}^n y_i^+ z_j^+ B(b_i^+,b_j^+) + \sum_{\substack{i,j=1\\ \lambda_i\neq\lambda_j}}^n y_i^- z_j^- B(b_i^-,b_j^-) + \sum_{i,j=1}^n y_i^+ z_j^- B(b_i^+,b_j^-) + \sum_{i,j=1}^n y_i^- z_j^+ B(b_i^-,b_j^+).
\end{equation}
Taking the norm $L^2(0,T;X)$, we deduce that  
\begin{equation}
    \lVert \mathcal{B}(y,z) \rVert_{L^2(X)}\leq C \big(\sum_{\substack{i,j=1\\ \lambda_i\neq\lambda_j}}^n \lVert y_i^+ z_j^+ \rVert_{L^2(L^2)} + \sum_{\substack{i,j=1\\ \lambda_i\neq\lambda_j}}^n \lVert y_i^- z_j^- \rVert_{L^2(L^2)} + \sum_{i,j=1}^n \lVert y_i^+ z_j^- \rVert_{L^2(L^2)} + \sum_{i,j=1}^n \lVert y_i^- z_j^+ \rVert_{L^2(L^2)}\big).
\end{equation}
with $C=\max_{x,y\in \{b_1^+,...,b_n^+,b_1^-,...,b_n^-\}}\lVert B(x,y)\rVert$  and $$\lVert f \rVert_{L^2(L^2)}^2:=\int_0^T\int_0^1 f(t,x)^2 dx\,dt$$ for all $f\in L^2(0,T;L^2(0,1))=L^2((0,T)\times(0,1))$.
To prove the quadratic estimate~\eqref{eq:qua estimate}, it is sufficient to show, for all $i,j\in \llbracket1,n\rrbracket$ such that $\lambda_i\neq \lambda_j$, the following inequalities stand:
\begin{equation}\label{eq:inegalité qua coord}
\begin{aligned}
    \lVert y_i^\pm z_j^\pm \rVert_{L^2(L^2)}\leq C\lVert y \rVert_{V(T)} \lVert z \rVert_{V(T)}, \quad  \lVert y_i^\pm z_j^\mp \rVert_{L^2(L^2)}\leq C\lVert y \rVert_{V(T)} \lVert z \rVert_{V(T)},
    \end{aligned}
\end{equation}
where $C$ is a constant depending independent of $y$ and $z$, $\pm$ and $\mp$ can be either $+$ or $-$ and $y_i^\pm z_j^\pm$ stands for either $y_i^+ z_j^+$ or $y_i^- z_j^-$ and  $y_i^\pm z_j^\mp$ stands for either $y_i^+ z_j^-$ or $y_i^- z_j^+$.
Using~\eqref{eq:expression explicite S-}-\eqref{eq:expression explicite S+}, we can develop the expression $y_i^\pm z_j^\pm$ and obtain, for all $t\in [0,T]$ 
\begin{equation}\label{eq:equation lemma a borner}
    \begin{aligned}
       \lVert y_i^\pm z_j^\pm \rVert_{L^2(L^2)}&=\lVert \big( (S(t)y^0)^\pm_i + \int_0^t\big(S(t-s)F(s)\big)^\pm_i ds\big)\big((S(t)z^0)^\pm_j + \int_0^t\big(S(t-s)G(s)\big)^\pm_j ds  \big)\rVert_{L^2(L^2)}\\
        &\leq \lVert (S(t)y^0)^\pm_i(S(t)z^0)^\pm_j \rVert_{L^2(L^2)}+ \lVert (S(t)y^0)^\pm_i\int_0^t(S(t-s)G(s))^\pm_jds\rVert_{L^2(L^2)} \\
    &+ \lVert (S(t)z^0)^\pm_j\int_0^t(S(t-s)F(s))^\pm_ids\rVert_{L^2(L^2)} \\&+ \lVert \int_0^t(S(t-s)G(s))^\pm_jds\int_0^t(S(t-s)F(s))^\pm_ids\rVert_{L^2(L^2)}.
    \end{aligned}
\end{equation}
Still assuming that  $T\leq \frac{1}{\operatorname{max}_{i\in \llbracket1,n\rrbracket}\lambda_i}$, we also suppose, for instance, that $0<\lambda_i\leq \lambda_j$, or more precisely $0< \lambda_i < \lambda_j$ due to the null condition. The same estimates hold if $\lambda_j < \lambda_i$. 
Using the expression of $S^-$~\eqref{eq:expression explicite S-}, the decomposition of $y^0=((y^0)^-_1,...,(y^0)^-_n,(y^0)^+_1,..,(y^0)^+_n)$ and $z^0=((z^0)^-_1,...,(z^0)^-_n,(z^0)^+_1,..,(z^0)^+_n)$ in the basis $\mathscr{B}$ of $\mathbb{R}^{2n}$, the following inequalities stands 
\begin{equation}\begin{aligned}
        \lVert (S(t)y^0)^-_i(S(t)z^0)^-_j \rVert_{L^2(L^2)}^2 &= \int_0^T\int_0^1 ((S(t)y^0)^-_i(x)(S(t)z^0)^-_j(x))^2 dx\,dt\\
        &=\int_0^T  \int_0^{t\lambda_i} ((y^0)_i^+(\lambda_it - x) (z^0)_j^+(\lambda_jt-x))^2 dx\, dt \\
        &+\int_0^T \int_{t\lambda_i}^{t\lambda_j} ((y^0)_i^-(x-\lambda_it) (z^0)_j^+(\lambda_jt-x))^2 dx \, dt\\
        &+\int_0^T\int_{t\lambda_j}^1 ((y^0)_i^-(x-\lambda_it) (z^0)_j^-(x-\lambda_jt))^2 dx \, dt.
\end{aligned}
\end{equation}
Using the respective change of variables $(t,x)\mapsto (\lambda_i t-x,\lambda_jt-x)$, $(t,x)\mapsto (x-\lambda_i t,\lambda_jt-x)$  and  $(t,x)\mapsto (x-\lambda_i t,x-\lambda_jt)$ the positivity of the integrated functions, we deduce that 
\begin{equation}\label{eq:estimation S^-y^0}\begin{aligned}
        \lVert (S(t)y^0)^-_i(S(t)z^0)^-_j \rVert_{L^2(L^2)}^2 &\leq \frac{1}{|\lambda_j-\lambda_i|}\bigg(\int_{0}^{\lambda_iT} ((y^0)_i^+(u))^2du \int_0^{\lambda_jT} ((z^0)_j^+(v))^2dv\\
        &+\int_{0}^{(\lambda_j-\lambda_i)T} ((y^0)_i^-(u))^2du \int_0^{(\lambda_j-\lambda_i)T} ((z^0)_j^+(v))^2dv +\\&+\int_{0}^1 ((y^0)_i^-(u))^2du \int_0^1( (z^0)_j^-(v))^2dv\bigg)\\
        &\leq  \frac{1}{|\lambda_j-\lambda_i|} \big(\lVert (y^0)_i^+ \rVert_{L^2}^2 \lVert (z^0)_j^+ \rVert_{L^2}^2 +  \lVert (y^0)_i^- \rVert_{L^2}^2 \lVert (z^0)_j^+ \rVert_{L^2}^2 +  \lVert (y^0)_i^- \rVert_{L^2}^2  \lVert (z^0)_j^- \rVert_{L^2}^2 \big)\\
        &\leq  \frac{3}{|\lambda_j-\lambda_i|} \lVert y^0 \rVert_X^2 \lVert z^0 \rVert_X^2,
\end{aligned}
\end{equation}
as the orthonormal basis $\mathscr{B}$ assures that $\lVert w \rVert_X^2 =\sum_i^{n} \lVert w_i^+\rVert_{L^2}^2+\sum_i^{n} \lVert w_i^-\rVert_{L^2}^2$  
for all $w=(w_1^+,...,w_n^+,w_1^-,...,w_n^-)\in X$.
The same computations, using the explicit expression~\eqref{eq:expression explicite S+} of $S^+$ and the change of variables $(t,x) \mapsto (x+\lambda_it,x+\lambda_jt)$, $(t,x) \mapsto (x+\lambda_it,2-x-\lambda_jt)$ and $(t,x) \mapsto (2-x-\lambda_it,2-x-\lambda_jt)$ assures that 
\begin{equation}\label{eq:estimation S^+y^0}
     \lVert (S(t)y^0)^+_i(S(t)z^0)^+_j \rVert_{L^2(L^2)}^2 \leq  \frac{3}{|\lambda_j-\lambda_i|} \lVert y^0 \rVert_X^2 \lVert z^0 \rVert_X^2.
\end{equation}
Then, the estimations~\eqref{eq:estimation S^-y^0}-\eqref{eq:estimation S^+y^0} can be formally written 
\begin{equation}\label{eq:estimation Sy^0}
     \lVert (S(t)y^0)^\pm_i(S(t)z^0)^\pm_j \rVert_{L^2(L^2)}^2 \leq  \frac{3}{|\lambda_j-\lambda_i|} \lVert y^0 \rVert_X^2 \lVert z^0 \rVert_X^2.
\end{equation}
Using estimation~\eqref{eq:estimation Sy^0}, we bound the second term in equation~\eqref{eq:equation lemma a borner}.
\begin{equation}\label{eq:estimation qua terme asym}
    \begin{aligned}
      \lVert (S(t)y^0)_i^\pm \int_0^t\big(S(t-s)G(s)\big)^\pm_j ds  \rVert_{L^2(L^2)} &= \lVert \int_0^T \mathrm{1}_{t\geq s}(s) (S(t)y^0)_i^\pm \big(S(t-s)G(s)\big)^\pm_j ds  \rVert_{L^2(L^2)}\\
      &\leq \int_0^T \lVert (S(t)y^0)_i^\pm \big(S(t-s)G(s)\big)^\pm_j  \rVert_{L^2(L^2)} ds \\
       &\leq \int_0^T \lVert (S(t)y^0)_i^\pm \big(S(t)S(-s)G(s)\big)^\pm_j  \rVert_{L^2(L^2)} ds 
    \end{aligned}
\end{equation}
Replacing in \eqref{eq:estimation Sy^0} the term $z^0$ by $S(-s)G(s)\in X$, we deduce that
\begin{equation}
    \begin{aligned}
      \lVert (S(t)y^0)_i^\pm \int_0^t\big(S(t-s)G(s)\big)^\pm_j ds  \rVert_{L^2(L^2)} &\leq \frac{\sqrt{3}}{\sqrt{|\lambda_j-\lambda_i|}}\int_0^T \lVert y^0 \rVert_X \lVert S(-s)G(s)  \rVert_X ds \\
      &=\frac{\sqrt{3}}{\sqrt{|\lambda_j-\lambda_i|}}\int_0^T \lVert y^0 \rVert_X \lVert G(s)  \rVert_X ds \\
    &=\frac{\sqrt{3}}{\sqrt{|\lambda_j-\lambda_i|}}\lVert y^0 \rVert_X\lVert G\rVert_{L^1(X)} 
    \end{aligned}
\end{equation}
using that $(S(s))_{s\in[0,T]}$ is a semigroup of isometries. The same inequalities yield the bound of the third term of equation~\eqref{eq:equation lemma a borner}
\begin{equation}
      \lVert (S(t)z^0)_j^\pm \int_0^t\big(S(t-s)F(s)\big)^\pm_i ds  \rVert_{L^2(L^2)} \leq \frac{\sqrt{3}}{\sqrt{|\lambda_j-\lambda_i|}}\lVert z^0 \rVert_X\lVert F\rVert_{L^1(X)}. 
\end{equation}
Last, we bound the fourth term of \eqref{eq:equation lemma a borner}
\begin{equation}
\begin{aligned}\label{eq:estimation qua terme croisé}
   \lVert \int_0^t(S(t-s)G(s))^\pm_jds\int_0^t(S(t-r)F(r))^\pm_idr\rVert_{L^2(L^2)} &=  \lVert \int_0^T\int_0^T\mathrm{1}_{t\geq s}\mathrm{1}_{t\geq r}(S(t-s)G(s))^\pm_j(S(t-r)F(r))^\pm_i drds\rVert_{L^2(L^2)} \\
   &\leq \int_0^T\int_0^T\lVert(S(t)S(-s)G(s))^\pm_j(S(t)S(-r)F(r))^\pm_i \rVert_{L^2(L^2)} drds.\\
\end{aligned}
\end{equation}
Using for all $s\in[0,t]$ and the fact that $S$ is a group of isometry
$$    \lVert(S(t)S(-s)G(s))^\pm_j(S(t)S(-r)F(r))^\pm_i \rVert_{L^2(L^2)} \leq  \frac{\sqrt{3}}{\sqrt{|\lambda_j-\lambda_i|}}\lVert G(s) \rVert_X \lVert F(r) \rVert_X,$$
it yields   \begin{equation}
\begin{aligned}
  \lVert \int_0^t(S(t-s)G(s))^\pm_jds\int_0^t(S(t-r)F(r))^\pm_idr\rVert_{L^2(L^2)}  &\leq\frac{\sqrt{3}}{\sqrt{|\lambda_j-\lambda_i|}} \int_0^T\int_0^T\lVert G(s) \rVert_X \lVert F(r) \rVert_X drds\\
   &\leq\frac{\sqrt{3}}{\sqrt{|\lambda_j-\lambda_i|}} \lVert G\rVert_{L^1(0,T;X)} \lVert F\rVert_{L^1(0,T;X)}.
\end{aligned}
\end{equation}
Adding the four estimations, we get that 
\begin{equation}
    \begin{aligned}
       \lVert y_i^\pm z_j^\pm \rVert_{L^2(L^2)}&\leq  \frac{\sqrt{3}}{\sqrt{|\lambda_j-\lambda_i|}}\big( \lVert y^0 \rVert_X \lVert z^0 \rVert_X+ \lVert F\rVert_{L^1(0,T;X)}\lVert z^0 \rVert_X + \lVert y^0 \rVert_X\lVert G\rVert_{L^1(0,T;X)} + \lVert F\rVert_{L^1(0,T;X)}\lVert G\rVert_{L^1(0,T;X)} \big)\\
       &\leq \frac{\sqrt{3}}{\sqrt{|\lambda_j-\lambda_i|}} \big(\lVert y^0 \rVert_X +  \lVert F\rVert_{L^1(0,T;X)}\big)\big(\lVert z^0 \rVert_X +  \lVert G\rVert_{L^1(0,T;X)}\big)\\
       &\leq \frac{\sqrt{3}}{\sqrt{|\lambda_j-\lambda_i|}} \lVert y\rVert_{V(T)}\lVert z\rVert_{V(T)}.
    \end{aligned}
\end{equation}
Using the arguments of~\eqref{eq:estimation S^-y^0}-\eqref{eq:estimation qua terme asym}-\eqref{eq:estimation qua terme croisé} to estimate $y_i^\pm z_j^\mp$, we obtain the analogous estimation
$$ \lVert y_i^\pm z_j^\mp \rVert_{L^2(L^2)}\leq   \frac{\sqrt{3}}{\sqrt{|\lambda_j+\lambda_i|}} \lVert y\rVert_{V(T)}\lVert z\rVert_{V(T)}$$
that is well defined as $\lambda_i+\lambda_j>0$ due to $\lambda_i>0,\lambda_j>0$. It conclude the proof of the inequalities~\eqref{eq:inegalité qua coord} and assures the quadratic estimate for $T\leq \frac{1}{\operatorname{max}_{i\in \llbracket1,n\rrbracket}\lambda_i}$
\begin{equation}\label{eq:qua estimate conclusion small intervall}\lVert \mathcal{B}(y,z)\rVert_{L^2(X)}\leq  \tilde{C} \lVert y\rVert_{V(T)}\lVert z\rVert_{V(T)} \end{equation}
where $\tilde{C}$ is a constant depending on the $\max_{x,y\in \{b_1^+,...,b_n^+,b_1^-,...,b_n^-\}}\lVert B(x,y)\rVert$ and the eigenvalues $(\lambda_i)_{i\in \llbracket 1,n\rrbracket}$.

\medskip
\noindent
\textit{Step 2: Extending equation~\eqref{eq:qua estimate} from small time to any $T>0$.}

\medskip
\noindent
Let us prove the quadratic estimate for any time $T$. Let $T>0$ and $N=\lfloor \frac{T}{T^0} \rfloor + 1$ where $T^0:=\frac{1}{\operatorname{max}_{i\in \llbracket1,n\rrbracket}\lambda_i}$. Taking $(T_i)_{i\in \llbracket0,N\rrbracket}$ such that $0=T_0<T_1<..<T_{N}=T$ and $|T_{i+1}-T_i|\leq T^0$ for all $i\in \llbracket0,N-1\rrbracket$, denoting $$\lVert y \rVert_{V^i(T)}:=\lVert y(T_i+\cdot) \rVert_{V(T_{i+1}-T_i)}, \quad \lVert z \rVert_{V^i(T)}:=\lVert z(T_i+\cdot) \rVert_{V(T_{i+1}-T_i)},$$ we decompose $\lVert B(y,z)\rVert_{L^2(X)}^2$ on intervals $[T_i,T_{i+1}]$ and use the inequality $(\sum_{i=0}^{N-1}a_i)^{1/2}\leq \sum_{i=0}^{N-1}a_i^{1/2}$ for all $(a_i)_{i\in \llbracket0,N-1\rrbracket}$ non negative real numbers to obtain the following inequality 
\begin{equation}
\begin{aligned}
\lVert \mathcal{B}(y,z)\rVert_{L^2(X)} &= \bigg(\sum_{i=0}^{N-1} \int_{T_i}^{T_{i+1}}\int_0^1 \lVert B(y(t,x),z(t,x))\rVert^2 dx dt \bigg)^{1/2}\\
&\leq \sum_{i=0}^{N-1} \bigg(\int_{T_i}^{T_{i+1}}\int_0^1 \lVert B(y(t,x),z(t,x))\rVert^2 dx dt \bigg)^{1/2}.
\end{aligned}
\end{equation}
As $T_{i+1}-T_i \leq T^0$, we use the inequality~\eqref{eq:qua estimate conclusion small intervall} on all intervals $[T_i,T_{i+1}]$ to deduce 
\begin{equation}\label{eq:estimation qua final-1}
\begin{aligned}
\lVert \mathcal{B}(y,z)\rVert_{L^2(X)} \leq \tilde{C}\sum_{i=0}^{N-1} \lVert y \rVert_{V^i(T)}\lVert z \rVert_{V^i(T)}.
\end{aligned}
\end{equation}
In particular, for all $i\in \llbracket 0,N-1\rrbracket$, using the definition $$ \lVert y \rVert_{V^i(T)} = \lVert S(t)y(T_i)\rVert_X + \int_0^{T_{i+1}-T_i} \lVert S(t-s)F(T_i+s) \rVert_X ds=\lVert y(T_i)\rVert_X + \int_{T_i}^{T_{i+1}} \lVert F(s) \rVert_X ds, $$
and the inequality
$$  \lVert y(T_i)\rVert_X \leq  \lVert y^0\rVert_X + \int_0^{T_i}\lVert F(s) \rVert_{X}ds,$$
we deduce that  $$ \lVert y \rVert_{V^i(T)}\leq \lVert y^0\rVert_X + \int_0^{T_{i+1}}\lVert F(s) \rVert_{X}ds$$
which yields, from ~\eqref{eq:estimation qua final-1}, to  
\begin{equation}\label{eq:estimation qua final}
\begin{aligned}
\lVert \mathcal{B}(y,z)\rVert_{L^2(X)} \leq \tilde{C}\sum_{i=0}^{N-1} \lVert y \rVert_{V^i(T)}\lVert z \rVert_{V^i(T)}\leq \tilde{C} N\lVert y \rVert_{V(T)}\lVert z \rVert_{V(T)}.
\end{aligned}
\end{equation}
As $N=\lfloor \frac{T}{T^0} \rfloor + 1$, \eqref{eq:estimation qua final} can be expressed as 
$$\lVert \mathcal{B}(y,z)\rVert_{L^2(X)} \leq C_T\lVert y \rVert_{V(T)}\lVert z \rVert_{V(T)}$$
where $C_T$ is a constant depending on $T$, $\max_{x,y\in \{b_1^+,...,b_n^+,b_1^-,...,b_n^-\}}\lVert B(x,y)\rVert$ and the eigenvalues $(\lambda_i)_{i\in \llbracket 1,n\rrbracket}$.
\end{proof}
\begin{remark}\label{rem:qua estimate L^1} Replacing the square by absolute value in the estimates of the proof of Lemma~\ref{lemma:quadratic estimate}, the Lemma can be extended directly to any maps $y,z$ of the form  $$y(t)= S_{-1}(t)y^0 + \int_0^tS_{-1}(t-s)F(s)ds, \quad z(t)= S_{-1}(t)z^0 + \int_0^tS_{-1}(t-s)G(s)ds$$
where $(y^0,F)$ and $(z^0,G)$ lie in $L^1(0,1;\mathbb{R}^{2n})\times L^1(0,T;L^1(0,1;\mathbb{R}^{2n}))$. In this case, the quadratic estimate became
\begin{equation}\label{eq:quadratic estimate L^1}
    \lVert \mathcal{B}(y,z)\rVert_{L^1((0,T)\times (0,1))} \leq C_T\big(\lVert y^0 \rVert_{L^1(0,1)}+\lVert F \rVert_{L^1((0,T)\times(0,1))}\big)\big(\lVert z^0 \rVert_{L^1(0,1)}+\lVert G \rVert_{L^1((0,T)\times(0,1))}\big).
\end{equation}
\end{remark}

\begin{remark}\label{rem:qua estimate L^1} 
Taking in $u\in L^2((0,T)\times(0,1))$, $v \in L^1((0,T)\times(0,1))$, using the Cauchy-Schwarz inequality, we obtain
$$\begin{aligned} \int_0^T\int_0^1|uv|& =  \int_0^T\int_0^1 |u| \sqrt{|v|}\sqrt{|v|}  \\
&\leq \bigg( \int_0^T\int_0^1 |u|^2|v|\bigg)^{1/2} \bigg( \int_0^T\int_0^1 |v|\bigg)^{1/2}\end{aligned},$$
as long as the two last terms are finite. 
Then,
using the changes of variable used in equation~\eqref{eq:estimation S^-y^0}, we get
$$  \int_0^T\int_0^1 |(S(t)y^0)^-_i|^2|(S(t)z^0)^-_j|\leq \frac{C}{|\lambda_i-\lambda_j|}\lVert y^0\rVert_X^2 \lVert z^0\rVert_{L^1}, $$
and 
$$ \int_0^T\int_0^1 |(S(t)z^0)^-_j|\leq CT\lVert z^0\rVert_{L^1}, $$
that implies 
\begin{equation}\label{eq:mixed quadratic estimate}\lVert (S(t)y^0)^-_i(S(t)z^0)^-_j \rVert_{L^1(L^1))} \leq C\sqrt{\frac{T}{|\lambda_i-\lambda_j|}} \lVert y^0\rVert_X \lVert z^0\rVert_{L^1(0,1)}\end{equation}
Then, using the arguments contains in the proof of Lemma~\ref{lemma:quadratic estimate} with the estimate~\eqref{eq:mixed quadratic estimate} yields the mixed inequality
\begin{equation}\label{eq:quadratic estimate L^1/L^2}
    \lVert \mathcal{B}(y,z)\rVert_{L^1((0,T)\times (0,1))} \leq \sqrt{T}C_T \lVert y\rVert_{V(T)}\big(\lVert z^0 \rVert_{L^1(0,1)}+\lVert G \rVert_{L^1((0,T)\times(0,1))}\big).
\end{equation}
for all $y\in V(T)$ and $z$ defined by $$z(t)= S_{-1}(t)z^0 + \int_0^tS_{-1}(t-s)G(s)ds$$
with $(z^0,G)$ in $L^1(0,1;\mathbb{R}^{2n})\times L^1(0,T;L^1(0,1;\mathbb{R}^{2n}))$.
\end{remark}

\bibliographystyle{plain}
\bibliography{biblio}

@article{boyer2011macrocontinuous,
  title={Macrocontinuous dynamics for hyperredundant robots: application to kinematic locomotion bioinspired by elongated body animals},
  author={Boyer, Fr{\'e}d{\'e}ric and Ali, Shaukat and Porez, Mathieu},
  journal={IEEE Transactions on Robotics},
  volume={28},
  number={2},
  pages={303--317},
  year={2011},
  publisher={IEEE}
}

@article{boyer2010poincare,
  title={Poincar{\'e}--Cosserat equations for the lighthill three-dimensional large amplitude elongated body theory: Application to robotics},
  author={Boyer, Frederic and Porez, Mathieu and Leroyer, Alban},
  journal={Journal of Nonlinear Science},
  volume={20},
  pages={47--79},
  year={2010},
  publisher={Springer}
}

@book{arnold1989mathematical,
  title={Mathematical methods of classical mechanics},
  author={Arnold, Vladimir Igorevich and Vogtmann, Karen and Weinstein, Alan},
  volume={60},
  year={1989},
  publisher={Springer}
}

@article{poincare1901forme,
  title={Sur une forme nouvelle des {\'e}quations de la m{\'e}canique},
  author={Poincar{\'e}, Henri and others},
  journal={CR Acad. Sci},
  volume={132},
  pages={369--371},
  year={1901}
}

@article{armanini2023soft,
  title={Soft robots modeling: A structured overview},
  author={Armanini, Costanza and Boyer, Fr{\'e}d{\'e}ric and Mathew, Anup Teejo and Duriez, Christian and Renda, Federico},
  journal={IEEE Transactions on Robotics},
  volume={39},
  number={3},
  pages={1728--1748},
  year={2023},
  publisher={IEEE}
}

@misc{holm1998eulerpoincareequationssemidirectproducts,
      title={The Euler-Poincare Equations and Semidirect Products with Applications to Continuum Theories},
      author={D. D. Holm and J. E. Marsden and T. S. Ratiu},
      year={1998},
      eprint={chao-dyn/9801015},
      archivePrefix={arXiv},
      primaryClass={chao-dyn},
      url={https://arxiv.org/abs/chao-dyn/9801015},
}

@Book{Cosserat1909,
  author    = {Cosserat, E. and Cosserat, F.},
  publisher = {A. Hermann et fils},
  title     = {Theorie des corps d{\'e}dormables},
  year      = {1909},
  url       = {https://books.google.fr/books?id=U3e4AAAAIAAJ},
}

@book{tucsnak2009observation,
  title={Observation and control for operator semigroups},
  author={Tucsnak, Marius and Weiss, George},
  year={2009},
  publisher={Springer Science \& Business Media}
}

@article{zheng2024full,
  title={Full state estimation of continuum robots from tip velocities: A cosserat-theoretic boundary observer},
  author={Zheng, Tongjia and Han, Qing and Lin, Hai},
  journal={IEEE Transactions on Automatic Control},
  year={2024},
  publisher={IEEE}
}

@misc{rodriguez2020boundaryfeedbackstabilizationintrinsic,
      title={Boundary feedback stabilization for the intrinsic geometrically exact beam model},
      author={Charlotte Rodriguez and Günter Leugering},
      year={2020},
      eprint={1912.02543},
      archivePrefix={arXiv},
      primaryClass={math.AP},
      url={https://arxiv.org/abs/1912.02543},
}

@article{Rodriguez2022Networks,
title = {Networks of geometrically exact beams: Well-posedness and stabilization},
author = {Charlotte Rodriguez},
journal = {Mathematical Control and Related Fields},
volume = {12},
number = {1},
pages = {49-80},
year = {2022}
}

@book{sharpe2000differential,
  title={Differential geometry: Cartan's generalization of Klein's Erlangen program},
  author={Sharpe, Richard W},
  volume={166},
  year={2000},
  publisher={Springer Science \& Business Media}
}

@article{Damping2013,
  author  = {Linn, J. and Lang, H. and Tuganov, A.},
  title   = {Geometrically exact Cosserat rods with Kelvin--Voigt type viscous damping},
  journal = {Mechanics Sciences},
  volume  = {4},
  number  = {1},
  pages   = {79--96},
  year    = {2013},
  doi     = {10.5194/ms-4-79-2013}
}

@techreport{tartar1981some,
  title={Some Existence Theorems for Semilinear Hyperbolic Systems in One Space Variable.},
  author={Tartar, Luc C},
  year={1981}
}

@article{bianchini2020revisitation,
title={Revisitation of a Tartar's result on a semilinear hyperbolic system with null condition},
author={Bianchini, Roberta and Staffilani, Gigliola},
journal={arXiv preprint arXiv:2001.03688},
year={2020}
}

@article{klainerman1986null,
  title={The null condition and global existence to nonlinear wave equations},
  author={Klainerman, Sergiu},
  journal={Nonlinear systems of partial differential equations in applied mathematics, Part},
  volume={1},
  pages={293--326},
  year={1986}
}

@article{tanabe1975equation,
  title={Equation of evolution},
  author={Tanabe, Hiroki},
  journal={English translation},
  year={1975},
  publisher={Iwanami, Pitman.}
}

@article{tartar2005compensation,
  title={Compensation effects in partial differential equations},
  author={Tartar, Luc},
  journal={Rend. Accad. Naz. Sci. XL Mem. Mat. Appl.(5)},
  volume={29},
  pages={395--453},
  year={2005}
}

@book{engel2000one,
  title={One-parameter semigroups for linear evolution equations},
  author={Engel, Klaus-Jochen and Nagel, Rainer},
  year={2000},
  publisher={Springer}
}

@misc{thys2026bioinspiredcontrolmodelsnake,
      title={Bio-inspired control model for snake locomotion based on Cosserat beam theory}, 
      author={Eliot Thys and Frédéric Boyer and Yacine Chitour and Petri Kokkonen and Vincent Lebastard and Swann Marx and Clément Moreau},
      year={2026},
      eprint={2609.31036},
      archivePrefix={arXiv},
      primaryClass={math.AP},
      url={https://arxiv.org/abs/2609.31036}, 
}

@article{antman2005parabolic,
  title={The parabolic-hyperbolic system governing the spatial motion of nonlinearly viscoelastic rods},
  author={Antman, Stuart S and Seidman, Thomas I},
  journal={Archive for rational mechanics and analysis},
  volume={175},
  number={1},
  pages={85--150},
  year={2005},
  publisher={Springer}
}

@article{wang2017beamdyn,
  title={BeamDyn: a high-fidelity wind turbine blade solver in the FAST modular framework},
  author={Wang, Qi and Sprague, Michael A and Jonkman, Jason and Johnson, Nick and Jonkman, Bonnie},
  journal={Wind Energy},
  volume={20},
  number={8},
  pages={1439--1462},
  year={2017},
  publisher={Wiley Online Library}
}

@article{tang2012stable,
  title={A stable and real-time nonlinear elastic approach to simulating guidewire and catheter insertions based on cosserat rod},
  author={Tang, Wen and Wan, Tao Ruan and Gould, Derek A and How, Thien and John, Nigel W},
  journal={IEEE Transactions on Biomedical Engineering},
  volume={59},
  number={8},
  pages={2211--2218},
  year={2012},
  publisher={IEEE}
}
\end{document}